\documentclass[10pt,reqno]{amsart}

\usepackage{cite}
\usepackage{setspace}
\usepackage[utf8]{inputenc}
\usepackage{amsmath}
\usepackage{amsthm}
\usepackage{amssymb}
\usepackage{amscd}
\usepackage{amsfonts}
\usepackage{latexsym}
\usepackage[hidelinks]{hyperref}
\usepackage{cite}
\usepackage{dirtytalk}
\usepackage{xcolor}
\usepackage[headings]{fullpage}
\usepackage{longtable}
\usepackage{enumitem}
\usepackage{comment}
\usepackage{multirow}
\usepackage{fancyhdr}
\usepackage{algpseudocode}

\theoremstyle{plain}
\newtheorem{theorem}{Theorem}
\newtheorem*{theorem*}{Theorem}
\newtheorem{corollary}{Corollary}
\newtheorem{lemma}{Lemma}

\newtheorem{conjecture}{Conjecture}
\newtheorem{proposition}{Proposition}
\newtheorem{fact1}{Number Theory Fact}
\newtheorem{fact2}{Harmonic Analysis Result}
\newtheorem{fact3}{Probability Theory Result}
\newtheorem{fact4}{Approximation Result}
\newtheorem{fact5}{Sieve Theory Fact}
\newtheorem{definition}{Definition}

\newtheorem*{remark}{Remark}

\newcommand{\lp}{\left}
\newcommand{\rp}{\right}
\newcommand{\ra}{\rightarrow}
\newcommand{\DD}{\mathcal{D}}

\newcommand{\TT}{\mathcal{T}}

\renewcommand{\AA}{\mathcal{A}}

\newcommand{\PP}{\mathcal{P}}

\newcommand{\E}{\mathbb{E}}
\newcommand{\I}{\mathbb{I}}
\newcommand{\R}{\mathbb{R}}
\newcommand{\N}{\mathbb{N}}

\newcommand{\Z}{\mathbb{Z}}
\newcommand{\C}{\mathbb{C}}
\renewcommand{\P}{\mathbb{P}}

\newcommand{\vj}{\mathbf{j}}

\allowdisplaybreaks

\begin{document}

\title{On the expected size of squarefree sums of the Legendre symbol}

\author[P.~Nosal]{Pawe{\l}~Nosal}
\address{University of Warwick, Mathematics Institute, Zeeman Building, University of Warwick, Coventry CV4 7AL}
\email{Pawe.Nosal@warwick.ac.uk}
\urladdr{\url{https://sites.google.com/view/pawelnosalmaths}}

\maketitle

\begin{abstract}
    We prove conjecturally sharp upper bounds for the low moments of squarefree sums of Legendre symbols $\frac{\log R}{R}\sum_{R \leq r \leq 2R}\big|\sum_{\square \nmid n \leq x}(\tfrac{n}{r})\big|^{2q}$, for $0\leq q \leq 1$ and $x \ll R^{0.49}$, where $r$ ranges over the primes in the interval $[R,2R]$, for large $R$. In particular, if $x$ tends to infinity, we prove $\frac{\log R}{R}\sum_{R \leq r \leq 2R}\big|\sum_{\square \nmid n \leq x}(\tfrac{n}{r})\big| = o(\sqrt{x})$, so a sum over squarefree integers of a typical Legendre symbol exhibits ``better than squareroot cancellation". We also prove analogous results for low moments of $\sum_{\square \nmid n \leq x}h(n)(\tfrac{n}{r}),$ where $h(n)$ is any multiplicative function taking values $\pm 1$ on primes. Finally, we prove order of magnitude results for low moments of smoothed out full sums of Legendre symbols when $x = cr$ for a fixed $0 < c<1$.\par
 The proofs of the first two results follow closely the strategy of a recent paper of Harper, which deals with moments of sums of Dirichlet characters. In the case of our paper, we rely on better than squareroot cancellation phenomena for low moments of Rademacher random multiplicative functions due to the same author. The key novelty in our work is dealing with issues arising from the lack of perfect orthogonality for prime averages of Legendre symbols and passing from deterministic to random averages using suitably chosen sieve weights. The proof of the final result makes use of the smooth version of P\'olya's Fourier expansion and the Siegel--Walfisz theorem.
\end{abstract}
\section{Introduction}
Let $\PP$ be the set of primes. In this paper, we are interested in the size of squarefree partial sums of Legendre symbols of conductor $r \in \PP$
\begin{equation}
   \sum_{\substack{n \leq x\\ \square \nmid n}}\lp(\frac{n}{r}\rp),
\end{equation}where $\square \nmid n$ means that $n$ is not divisible by any integer square other than $1$. Partial sums of $1$-bounded multiplicative functions are one of the most well-studied topics in analytic number theory. A usual heuristic says that partial sums of any non-trivial function $f$ like this should exhibit squareroot cancellation, since sums of objects with multiplicative structure might look like a corresponding random walk. Therefore, we expect
\begin{equation*}
    \sum_{\substack{n \leq x \\}}f(n) \ll x^{1/2+\epsilon},
\end{equation*}for any $\epsilon >0$. Quite often, we can recover a partial result of this shape. As one of the most important examples, for any non-trivial Dirichlet character $\chi$ of conductor $r$ and any $N$ we have the P\'olya--Vinogradov bound
\begin{equation}\label{polya_vinogradov}
    \lp|\sum_{N<n\leq N+x}\chi(n)\rp| \ll r^{1/2}\log r.
\end{equation}In fact, one could show that this is not far from the optimal global bound; see for example \cite[Theorem~9.23]{Montgomery_Vaughan_2006}. When $x$ is proportional (but not extremely close) to $r$, this suggests that we should not hope to have anything better than squareroot cancellation. Provided $r$ is prime (in fact, in a more general setting), Burgess showed an alternative bound which incorporates the length of the character sum. He proved that 
\begin{equation*}
    \bigg|\sum_{n \leq x}\chi(n)\bigg| \ll_{\epsilon,k}x^{1-1/k}r^{(k+1)/4k^2 + \epsilon},
\end{equation*}for any $k \in \N$ and $\epsilon>0$. Under GRH, one could do even better and prove essentially squareroot cancellation, missing only a factor of $r^{\epsilon}$. Until recently, even average behaviour of character sums mod $r$ of length $x$
\begin{equation*}
    \frac{1}{r-1}\sum_{\chi}|\sum_{n \leq x}\chi(n)|
\end{equation*}remained a mystery. On this topic, in a development of Harper \cite{harper2023typicalsizecharacterzeta}, he proved the following theorem:
\begin{theorem*}{(Harper,\cite[Theorem~1]{harper2023typicalsizecharacterzeta})}\\
    Let $r$ be a large prime. Then, uniformly for any $1 \leq x  \leq r$ and any $0 \leq q \leq 1,$ we have 
    \begin{equation}\label{typical_size_harper}
    \frac{1}{r-1}\sum_{\chi}|\sum_{n \leq x}\chi(n)|^{2q}  \ll \lp(\frac{x}{1+(1-q)\sqrt{\log \log 10L}}\rp)^q,
    \end{equation}where $L:= L_r = \min \{x,r/x\}$.
\end{theorem*}Consequently, we know that for a \say{typical} character $\chi$ modulo $r$, the partial sum $\sum_{n \leq x}\chi(n)$ enjoys better than squareroot cancellation, as long as $x=o(r)$ and $x \ra \infty$. Very roughly, it happens because for a huge prime $r$, the low moments of the partial sums of characters modulo $r$ should behave like the corresponding moments of the partial sums of certain random objects called Steinhaus random multiplicative functions. Prior to \cite{harper2023typicalsizecharacterzeta}, in \cite{HARPER_2020} Harper showed that the order of these moments is the shape of the right hand side of \eqref{typical_size_harper}, with $\log \log (10L)$ replaced by $\log \log x$. For $n<r$ both the character average and the expectation of the Steinhaus random multiplicative function satisfy an exact orthogonality relation, which could provide a rigorous transition path between the deterministic and random setting, without destroying the delicate logarithmic saving. Hence, following this philosophy, in the proof of \eqref{typical_size_harper} Harper adjusted his ideas from \cite{HARPER_2020} to averages of character sums while incorporating a randomisation argument that from some point allowed him to pass to means of random multiplicative functions instead. For those, he managed to adapt his argument from \cite{HARPER_2020}. With slight modifications, in \cite{harper2023typicalsizecharacterzeta} he also proved a version of the above theorem for partial sums of characters with a multiplicative twist $h(n)$:
\begin{theorem*}{(Harper,\cite[Theorem~3]{harper2023typicalsizecharacterzeta})}\\Let $r$ be a large prime. Then, uniformly for any $1 \leq x  \leq r$, any $0 \leq q \leq 1$, and any multiplicative function $h(n)$ that has absolute value $1$ on primes and absolute value at most $1$ on prime powers, we have 
    \begin{equation}\label{typical_size_twisted_harper}
    \frac{1}{r-1}\sum_{\chi}|\sum_{n \leq x}h(n)\chi(n)|^{2q}  \ll \lp(\frac{x}{1+(1-q)\sqrt{\log \log 10L}}\rp)^q,
    \end{equation}where $L:= L_r = \min \{x,r/x\}$.
\end{theorem*}Following this work of Harper, there has been much related work on upper bounds for different character sums. In \cite{wang_Xu} Wang and Xu proved that, conditionally on GRH for all $L$-functions modulo $r$ and the Ratios Conjecture for the family of $L$-functions associated to the primitive characters modulo $r$, \eqref{typical_size_twisted_harper} holds for longer ranges of $x$, when we choose $h(n) = \lambda(n),$ the Liouville function. This establishes a case of Harper's conjecture from \cite{harper2023typicalsizecharacterzeta}, which if shown to be true unconditionally would have impressive consequences for cancellations for short interval sums of the M\"obius function. In a different setting, following their own work on the random side \cite{hardy2026helsonsconjecturesmoothnumbers}, in \cite{hardy2026charactersumssmoothnumbers} Hardy and Xu showed a bound of similar shape to \eqref{typical_size_harper}, when we take our sums to only go over smooth integers and $q=1/2$. Interestingly, unlike in the previously mentioned works, their proof of the character sum bound does not directly compare to the random multiplicative case. Most recently, Leung \cite{leung2026lowmomentsautomorphicrandom}, Hamdan, Leung and Wong \cite{hamdan2026lowmomentsheckeeigenvalue}, and Xu and Zheng \cite{xu2026typicalsizeheckeeigenvalue} used the same machinery to explore the \say{better than squareroot cancellation} phenomena in the context of automorphic forms. \par
In this paper we adapt the methods of Harper to study average behaviour of squarefree sums of Legendre symbols for a prime chosen uniformly at random from $[R,2R]$ for a large $R$ 
\begin{equation*}
    \frac{\log R }{R}\sum_{\substack{R \leq r \leq 2R\\ r  \in \PP}}\big|\sum_{\substack{n \leq x \\ \square \nmid n}} (\tfrac{n}{r})\big|. 
\end{equation*}One reason to be interested in the squarefree sums is that their behaviour is intimately connected to the behaviour of the full sum, since
\begin{equation}\label{connection}
    \sum_{m \leq x}(\tfrac{m}{r}) = \sqrt{x}\sum_{\substack{\square \nmid n\\ n \leq x}}\frac{(\tfrac{n}{r})}{\sqrt{n}} - \sum_{\substack{\square \nmid n \\ n \leq x}}(\tfrac{n}{r})\lp\{\sqrt{\tfrac{x}{n}}\rp\},
\end{equation}where $\{x\}$ denotes the fractional part of $x$. This is straightforward from the fact that $(\tfrac{n}{r}) = (\tfrac{\text{sf}(n)}{r})$, where $\text{sf}(n)$ denotes the squarefree part of $n$. If the second term on the right hand side can be shown to be negligible, we could study the weighted squarefree sum and recover non-trivial information about the full sum. Potentially, understanding the squarefree sum of Legendre symbols can be viewed as a line of attack towards understanding the full sum. Also, as seen in \eqref{connection}, the full sums smooth themselves out, which might hide their actual behaviour. This makes the squarefree sums a more natural thing to study, even more so on the random side. \par
Apart from being interesting in their own right, these sums occur organically in many places. For example, Munsch \cite{munsch} used his improvements of upper bounds on character sums of this type to study the distribution of squarefull numbers in arithmetic progressions. In another work, Booker and Pomerance \cite{Booker_Pomerance} applied them to find squarefree and conductor-smooth solutions to linear congruences. When it comes to taking averages of these sums, related quantities (sums over primes of $\chi_d$ averaged over fundamental discriminants $d$) can also be related to bounding torsion of class groups (see for example \cite{Heath-Brown_Pierce_2017}) and studying averages of quadratic $L$-functions over fundamental discriminants.\par
Unsurprisingly, in many ways, working with squarefree character sums turns out to be harder than working with the full sums. For example, neither the P\'olya-Vinogradov inequality nor the Burgess bounds are known to hold in general in this setting. However, as a consequence of these two, in the aforementioned work Munsch proved that for a general non-trivial Dirichlet character
\begin{equation}
    \bigg|\sum_{\substack{n \leq x \\
    \square \nmid n}} \chi(n)\bigg|\ll \left\{ \begin{array}{c}
    x^{1/2}r^{1/4}(\log r)^{1/2},\\
    x^{1/2}(\log x)r^{3/16+\epsilon},
    \end{array}\right.
\end{equation}for any $\epsilon>0$. These remain to be the best unconditional bounds for squarefree sums of the Legendre symbols. A natural question arises: how far are these from what happens for a \textit{typical} Legendre symbol?\par
The behaviour of squarefree sums of a randomly chosen character modulo $r$ is described by \eqref{typical_size_twisted_harper} after we choose $h(n) = \I\{\text{sf}(n)=n\}$, but we cannot infer any information about the Legendre symbol specifically. In this work, we modify Harper's tools to show that for a typical prime, if $x \ll r^{0.49}$, these sums exhibit better than squareroot cancellation.\par
In another one of his papers \cite[Number Theory Result~3]{harper2022notecharactersumsshort} Harper showed that the size of the second moment (averaged over primes) of a sum of Legendre symbols with fixed complex coefficients can be upper bounded, up to an error term, by the expectation of the second moment of the same sum, with Legendre symbols $(\tfrac{n}{r})$ exchanged with yet another random object $f(n)$, the completely multiplicative Rademacher random multiplicative functions (see Number Theory Fact \ref{nt_fact} below). This family of random variables is defined to be independent Rademacher random variables on prime values and extends to $\N$ to make $f$ completely multiplicative as a function of $n$. If we choose the complex coefficients to be the indicator function of being squarefree, the relation between averages of Legendre symbols and completely multiplicative Rademacher random multiplicative functions extends to the setting of squarefree sums. Evaluated at a squarefree number, the completely multiplicative Rademacher random multiplicative function becomes what is known as the usual Rademacher random multiplicative function. This random function is $0$ on integers divisible by a square and matches the completely multiplicative version on squarefree numbers. Crucially, in \cite{HARPER_2020} Harper also proved identical moments upper bounds for partial sums of Rademacher random multiplicative functions as in the Steinhaus case. It seems plausible that one could try to adapt the randomisation methods of \cite{harper2023typicalsizecharacterzeta} for this different averaging and prove analogous results for a squarefree sum of a Legendre symbol modulo a \say{typical} prime. However, the Legendre symbols and Rademacher random multiplicative functions are only connected in a very weak sense, so it is not clear if this argument goes through. In this paper we show that it does. \par
Unfortunately, as the reader will be able to see imminently by studying our theorems, we do not prove results of the same strength as Harper, being unable to study moments of sums of length $x \gg r^{1/2}$. The main reason for that comes from the error terms we encounter when we try to pass from averages of Legendre symbols to the random side. There are also additional complications which come from the fact that unlike their Steinhaus cousins, the completely multiplicative Rademacher random multiplicative functions are \textit{not} orthogonal on numbers divisible by a square. \par
Apart from the main results of this paper, we also prove a lower bound for the low moments of smoothed out full sums of the Legendre symbol modulo $r$. These sums are approximations to the full sum of the Legendre symbol of length $x = cr,0< c<1$. This is of independent interest and does not use the connection between random and deterministic averages. On the contrary, the key role is played by the periodicity of Legendre symbols, which is a property that random multiplicative functions do not have. 

\subsection{Notation}
Throughout the paper we adopt the usual asymptotic notation. We write $f \ll g$, in the Vinogradov notation, or $f = O(g)$ in the Landau (or \textit{big O}) notation to mean $|f(x)| \leq C g(x)$, for some constant $C>0,$ as $x \ra \infty$. Similarly, we write $f(x) = o(g(x))$ to signify that $|(f/g)(x)| \ra 0$ as $x \ra \infty$, $f(x) \asymp g(x)$ to mean that both $f(x) \ll g(x) \text{ and }g(x) \ll f(x)$ hold, and $f(x) \sim g(x)$ if $(f/g)(x) \ra 1$. For $x \in \R$, we use the symbols $\{x\}, \lfloor x \rfloor, ||x||$ to respectively mean the fractional part of $x$, the integer part of $x$, and the distance of $x$ from the closest integer. We write  $\square$ to denote any element of the set of integer squares strictly greater than $1$, $\text{sf}(n)$ for the squarefree part of $n \in \N$ and $p(n)$ and $ P(n)$ for the smallest and biggest prime factors of $n$ respectively. For any arithmetic functions $f,g: \N \ra \C$ we use the notation
\begin{equation*}
    f\ast g(n) = \sum_{ab=n}f(a)g(b),
\end{equation*}for their Dirichlet convolution. Define 
\begin{equation*}
    d_k(n):=\underbrace{ 1\ast...\ast1}_{\text{$k$  times}}(n)
\end{equation*}to be the $k$-fold divisor function. Especially, notice that
\begin{equation*}
 d_2(n) = d(n) = \sum_{d \mid n}1
\end{equation*}is the usual divisor function. To lighten the notation and underline the similarities between deterministic and random averages, for any function $W(r)$ we introduce 
\begin{equation*}
    \E^rW(r): = \frac{1}{|\PP\cap[R,2R]|}\sum_{\substack{R \leq r \leq 2R\\r \in \PP}}W(r) \sim \frac{\log R}{R}\sum_{\substack{R \leq r \leq 2R\\r \in \PP}}W(r).
\end{equation*}Moreover, we formalize the following few definitions.

\begin{definition}{Rademacher and Extended Rademacher random multiplicative functions}\\
Let $(f(p))_{p \in \PP}$ be a set of independent random variables indexed by primes, such that for any $p \in \PP, f(p) = \pm 1$ with probability $\tfrac{1}{2}$ . Then, for any $n \in \N$ define 
\begin{equation*}
   f(n) : = \left\{\begin{array}{cc}
     0  &  \text{ if } \square \mid n, \\
      \prod_{p \mid n}  f(p)& \text{ if }\square \nmid n,
   \end{array} \right.
\end{equation*}and $f(1)=1$. We call $f(n)$ the Rademacher random multiplicative function (Rademacher RMF). We also define
\begin{equation*}
    f^{*}(n) : = \prod_{p^{\alpha_p}\mid \mid n }f(p)^{\alpha_p},
\end{equation*} and $f^{*}(1) = 1$, so that $f^{*}(n)$ is completely multiplicative. We call $f^{*}(n)$ the extended (or completely multiplicative) Rademacher RMF.
\end{definition}

\begin{definition}{Smooth and rough numbers}\label{smooth}\\
Let $y \in \N$. We say that an integer $n$ is $y$-smooth if $P(n)\leq y$. We say $n$ is $y$-rough if $p(n)>y$.  Furthermore, define
    $$\Psi(x,y) = \#\{n \leq x, n \text{ is } y \text{-smooth}\} = \#\{n \leq x, P(n) \leq y\}.$$
\end{definition}
\noindent{For all the sieve-theoretic nomenclature, the reader is advised to consult \cite{Friedlander_Iwaniec}.}

\subsection{Statement of results}
The main theorem of our paper is the following upper bound for low moments of the squarefree partial sums of Legendre symbols.
\begin{theorem}\label{main_thm}
    Let $R$ be a large number. Then uniformly for any $1 \leq x = O(R^{0.49})$  and any $0 \leq q \leq 1$, we have
    \begin{equation}
        \frac{\log R}{R}\sum_{\substack{R\leq r\leq 2R\\ r \in \PP}} \bigg| \sum_{ \substack{{n \leq x} \\   \square \nmid n}} \lp(\frac{n}{r} \rp)\bigg|^{2q} \ll \Biggl(\frac{x}{1 + (1-q)\sqrt{\log\log x}} \Biggr)^q
    \end{equation}
\end{theorem}We also prove the following generalisation which corresponds to \cite[Theorem~3]{harper2023typicalsizecharacterzeta}. The changes are made due to Rademacher RMFs being distributed in $\{0,\pm 1\}$.

\begin{theorem}\label{second_theorem}
    Let $R$ be large. Then, uniformly for $x =O(R^{0.49}), 0 \leq q \leq 1$, and any multiplicative function $h(n)$ taking values in $ \{\pm1\}$ for primes we have 
    \begin{equation*}
        \frac{\log R}{R}\sum_{\substack{R \leq r \leq 2R\\ r \in \PP}}\bigg|\sum_{\substack{n \leq x \\ \square \nmid n}}h(n)(\tfrac{n}{r})\bigg|^{2q} \ll \Biggl(\frac{x}{1 + (1-q)\sqrt{\log\log x}} \Biggr)^q.
    \end{equation*}
\end{theorem}There is nothing special about the $0.49$ in the above theorems, and our methods can be adapted straightforwardly for any fixed exponent $<1/2$. As all of this paper can be viewed through the lens of comparison to \cite{harper2023typicalsizecharacterzeta}, we briefly discuss the differences in the main theorems of both papers. As mentioned, we cannot show better than squareroot cancellation on the whole range of $x \leq r$ due to the lack of perfect orthogonality for averages of Legendre symbols. However, we believe that on the missing range the above bounds are preserved, so the $\log \log x$ in statement of Theorem \ref{main_thm} does \textit{not} become $\log \log (r/x)$ like in Harper's work. We formulate and justify the conjecture in the last section. Additionally, one could wonder about the lower bounds, as the statement of \cite[Theorem~2]{HARPER_2020} provides matching lower bounds for the expected size of sums of the Rademacher RMFs. This leads us to conjecture that Theorems \ref{main_thm} and \ref{second_theorem} are sharp. In a very recent preprint \cite{harper2026lowerboundslowmoments} Harper managed to establish lower bounds matching  \eqref{typical_size_harper} and \eqref{typical_size_twisted_harper} on the range $x\leq r^{0.499} $. At the current stage, it remains unclear to the author how (and whether) this approach could be generalised to our setup. A priori there seems to be an additional issue obstructing our methods from achieving lower bounds: to get the desired upper bound we use upper bound sieve weights and detecting primes using sieves is challenging. \par
In our last result we address a related question and show sharp lower bounds for prime averages of the long, smoothed out full sums of Legendre symbols. In one of the earliest results concerning prime averages of sums of Legendre symbols, Montgomery and Vaughan \cite{Montgomery_Vaughan_1979} studied the moments of 
\begin{equation*}
    \max_N \bigg|\sum_{n=1}^N (\tfrac{n}{r})\bigg|,
\end{equation*}for  a random prime $r  \in [2,R]$. They were able to show
\begin{theorem*}{(Montgomery-Vaughan, \cite[Theorem~2]{Montgomery_Vaughan_1979})}\label{average_max_mont_vaughan}\\
For any $k>0$ and large $R$ we have
\begin{equation*}
    \sum_{\substack{2 < r \leq R\\ r \in \PP}}\max_{N}\bigg|\sum_{n=1}^N (\tfrac{n}{r})\bigg|^{2k}\ll_k \pi(R)R^k.
\end{equation*}
\end{theorem*}This straightforwardly implies that 
\begin{equation*}
    \E^r \bigg|\sum_{n =1}^N (\tfrac{n}{r})\bigg|^{2k}\ll_k R^k,
\end{equation*}for any $N$. If we choose $N$ which is proportional to $R$, a bound like this implies squareroot cancellation. Heuristically one could expect that this is not far from the optimal bound, as there are $\sqrt{x}$ squares up to $x$, on which the Legendre symbol always takes value $1$, regardless of the modulo $r$. In this spirit, we show that when $N\approx cR, 0<c<1$ , the expected size of a smoothed out version of the full sum of Legendre symbols is bounded below by $\sqrt{R}$.  The role of smooth weights below is to approximate the indicator function $\I\{n\leq x_r\}$ while getting away from analytic obstructions coming from the sharp cutoff. 
\begin{theorem}\label{lower_bound}
Let $0 \leq q \leq 1, 0 < c <1$ be given. Let $\delta>0$ be such that $\delta \leq \min\{10^{-7}||c||^{1.02},10^{-3000}\}$. For any $r \in \PP\cap [R,2R]$ define $L_r: = \lfloor \delta r \rfloor$ and $\omega_{x,r}: \Z/r\Z \ra \R_{\geq 0}$ by 
    \begin{equation*}
       \omega_{x,r}(n) = \begin{cases} 1 + \frac{n-L_r}{L_r} \text{ for } 0 \leq n\leq L_r \text{ mod }r \\
        1 \text{ for } L_r \leq n \leq x \text{ mod }r\\
        1 - \frac{n-x}{L_r} \text{ for } x \leq n \leq x+L_r \text{ mod }r\\
        0 \text{ for } x+L_r < n \leq r-1 \text{ mod }r.    
       \end{cases}
    \end{equation*}Then, for $x_r = \lfloor cr\rfloor$
    \begin{equation*}
        \E^{r}\bigg|\sum_{n \leq r} (\tfrac{n}{r})\omega_{x_r,r}(n)\bigg|^{2q} \gg_{\delta,c} R^{q} 
    \end{equation*}
\end{theorem}As an uncomplicated consequence of Theorem \ref{lower_bound} and the result of Montgomery and Vaughan, we can show that this bound is sharp.
\begin{corollary}\label{magnitude_for_long_sums}
    With the same notation and assumptions as in Theorem \ref{lower_bound} we have 
    \begin{equation*}
        \E^{r}\bigg|\sum_{n \leq r} (\tfrac{n}{r})\omega_{x_r,r}(n)\bigg|^{2q}\asymp_{c,\delta} R^{q}.
    \end{equation*}
\end{corollary}

\subsection{Overview of the method }
The main machinery in the proofs of Theorems \ref{main_thm} and \ref{second_theorem} is based on \cite{harper2023typicalsizecharacterzeta}, but modified versions of the underlying ideas existed in Harper's related papers. Because of this, there are already a few detailed discussions of this argument, so we direct the reader to consult them. An in-depth explanation of the original argument in the random setting can be found in \cite{HARPER_2020}; \cite{harper2023typicalsizecharacterzeta} mostly focuses on the relation between character and RMF averages and necessary changes to the idea. For a big picture view of the latter, one can also see the recent ICM survey of Harper \cite{harper2025_ICM}. In this section we give a very rough overview of the method and describe the modifications we make to the tools of \cite{harper2023typicalsizecharacterzeta} to make them applicable to our situation. \par
Following the philosophy of \cite{harper2023typicalsizecharacterzeta}, our goal is to upper bound the character averages by expectations of genuinely random quantities. We want to show something resembling (but not exactly)
\begin{equation}\label{sum_to_Euler_product}
    \E^r \bigg|\sum_{\substack{n \leq x\\ \square \nmid n}}(\tfrac{n}{r})\bigg|^{2q}\ll x^{q}\E\bigg(\frac{1}{\log P}\int_{-1/2}^{1/2}|F_{P}^{\text{rand}}(1/2+it)|^2dt\bigg)^q.
\end{equation}Here
\begin{equation*}
    F_P^{\text{rand}}(s) := \prod_{p \leq P} \big(1+\frac{f(p)}{p^{s}}\big),
\end{equation*}is a random Euler product for $f(p)$ the Rademacher RMF, and $P$ is a parameter at our disposal. To do this, at some point we need to use the tools that enable us to transition from deterministic to random averages, but as mentioned, these exist only when working with the second moment. Hence we try finding a deterministic version of the argument Harper used to prove corresponding bounds on the random side, until we get to a second moment, at which point we can transition to random quantities.\par
As we can see, the right hand side of \eqref{sum_to_Euler_product} does not have any dependence on primes $p$ larger than $P$. The first of the crucial observations of Harper that led to finding the delicate saving in the random setting, was that we can get rid of the influence of the big primes on the left hand side with a conditioning argument. One uses the tower law for expectations to condition on the values that RMFs take at primes smaller than or equal to $P$. Then, while these are \say{frozen}, an application of H\"older's inequality allows us to pass to conditional second moments, and orthogonality of Rademacher RMFs successfully gets rid of randomness of primes larger than $P$. We would like to impose the same conditioning argument for character averages up to that point and pass from second conditional moments of characters to conditional second moments of RMFs. However, in the deterministic setting like ours or that of \cite{harper2023typicalsizecharacterzeta}, it is unlikely that this argument goes through. Unlike the RMFs, the values of the Legendre symbol modulo $r$ at primes are not really independent from one another and there are events on the random side, which take place with probability much smaller than $\log R/R$. \par
In \cite{harper2023typicalsizecharacterzeta} Harper overcomes it by noting that there is an alternative, coarser conditioning, which is effective on both random and deterministic sides. Since the goal is to pass to something like the right hand side of \eqref{sum_to_Euler_product}, it is enough to use any conditioning that fixes the behaviour of the $|F_P^{\text{rand}}(1/2+it)|$ (or rather the corresponding Euler products with characters). In particular, since the logarithm of the absolute value of the Euler product can be rewritten as an exponential sum over small primes, it is enough to condition on the values of these sums at time $t$, rather than values of Legendre symbols or Rademacher RMFs at all the small primes. Additionally, a small change in $t$ keeps these sums basically unchanged, so it is enough if we \say{freeze} their behaviour on a net of values of $t$ instead of all the $t$ under consideration. This conditioning seems more promising, but the way we impose it is important, as we need to be able to transfer it from the deterministic to the random average. However, if it works and we can successfully pass to the right hand side of \eqref{sum_to_Euler_product}, we can refer to the tools coming from the theory of Gaussian Multiplicative Chaos covered in \cite{HARPER_2020} to show that 
\begin{equation*}
    \E\bigg(\int_{-1/2}^{1/2}|F_{P}^{\text{rand}}(1/2+it)|^2dt\bigg)^q \ll \bigg(\frac{\log P}{1+(1-q)\sqrt{\log \log P}}\bigg)^q.
\end{equation*}This provides us with the necessary saving, given that $P$ is comparable to $x$ on a double logarithmic scale. The procedure looks heuristically sound, but as in \cite{harper2023typicalsizecharacterzeta} one needs to show that we can transition from averages of deterministic objects with their conditioning to the random versions. We also need to make sure that we are able to recover the crucial GMC upper bounds, while having less information on the random side. \par
Moreover, unlike in the character averages case of \cite{harper2023typicalsizecharacterzeta}, the orthogonality provided by prime averages of Legendre symbols is not perfect (see for example Number Theory Fact \ref{nt_fact} below), so the main property that captures similarity between deterministic and random averages is damaged in our case. We modify some of the major analytic players of \cite{harper2023typicalsizecharacterzeta}, which is done mostly in Lemma \ref{even_moment_estimate} and Propositions \ref{deterministic_to_random} and \ref{deterministic_to_random_2}. Out of all these, most of the heavy lifting is done by Proposition \ref{deterministic_to_random}, which we use to pass from deterministic to random averages. This randomisation argument, along with some combinatorial reductions done in Lemma \ref{even_moment_estimate}, is the main novelty of our work. In the process we use the upper bound sieve, which is a composition of a combinatorial sieve with a standard upper bound sieve described in detail in the subsequent section. The structure of the sieve is crucial for the way we prove Proposition \ref{deterministic_to_random}. The remaining modifications in the proofs come from the difference in behaviour of Euler products of Rademacher and Steinhaus RMFs. Unfortunately, as the error in the correspondence between Legendre symbols and RMFs gets worse as we increase the length of the sums, our ability to prove Theorem \ref{main_thm} on the full range of $x$ is directly impacted.  Apart from this, there is also another obstacle preventing us from extending our results to longer sums. Essentially,  unlike Steinhaus RMFs, the extended Rademacher RMFs do not have orthogonality on numbers which are not squarefree, so that counting problems that we need to deal with are more difficult to keep track of. This is reflected in the statement of Lemma \ref{even_moment_estimate}, which compared with \cite[Lemma~1]{harper2023typicalsizecharacterzeta} essentially loses a factor of $\log x/\log P.$  \par
The proof of Theorem \ref{lower_bound} follows a much simpler line of reasoning. The key ingredient is establishing a lower bound of shape $R$ for the second moment of the smoothed version of the full Legendre symbol sum. Then, the aforementioned result of Montgomery and Vaughan provides us with upper bounds on arbitrary positive moments and we can use H\"older's inequality as in \cite[Page~7]{harper2026lowerboundslowmoments} to complete the proof of Theorem \ref{lower_bound}. The idea for establishing the second moment lower bound stems from P\'olya's Fourier expansion for character sums, which says that for a primitive character $\chi$ modulo $r$ we have
\begin{equation}\label{polya_fourier_original}
    \sum_{n \leq x}\chi(n) = \tau(\chi)\sum_{0<|k| \leq K}\frac{\overline{\chi(k)}}{k}(e_r(xk)-1) + O\bigg(\frac{r \log r}{K}\bigg).
\end{equation}If we could take $K$ to be small compared to $x$, we see that it would allow us to work with shorter sums. Especially, if $\chi$ is the Legendre symbol $(\tfrac{.}{r})$, if we were able to take $K= (\log R)^A, A>0$, this would make it possible to access the lower bounds of the second moments of the sums we are interested in. That is, after passing to the short sums, for any coefficients $a_k(r)$ one sees that we can expand the second moment
\begin{equation*}
    \E^r \bigg|\sum_{k\leq K}a_k(r)(\tfrac{k}{r})\bigg|^2 = \E^r \sum_{\square\nmid s}\bigg|\sum_{\substack{k \leq K\\\text{sf}(k)=s}}a_k(r)\bigg|^2 + \frac{\log R}{R}\sum_{\substack{\square\nmid s_1, s_2 \\ s_1\neq s_2}}\sum_{\substack{k_1 \leq K\\\text{sf}(k_1)=s_1}}\sum_{\substack{k_2 \leq K\\\text{sf}(k_2)=s_2}}\sum_{\substack{R\leq r \leq 2R\\ r \in \PP}}(\tfrac{s_1s_2}{r})a_{k_1}(r)\overline{a_{k_2}(r)}.
\end{equation*}Assuming $a_k(r)$ are like in \eqref{polya_fourier_original}, for $K \leq (\log R)^A$ partial summation and the Siegel--Walfisz theorem provide us with good enough cancellation for character sums over primes to disregard the second term in the right hand side above. Then, to prove lower bounds for the second moment of $\sum_{n \leq x}(\tfrac{n}{r})$, it is enough to lower bound contributions coming from the tuples $(n_1,n_2)$ such that $\text{sf}(n_1)=\text{sf}(n_2)$. In fact this argument would have gone through if we were able to take $K \asymp R^{1/2 - \xi}$ for some $\xi>0$, as we could use partial summation to get rid of the contribution of $(\log R)^A \leq |k| \leq R^{1/2-\xi}$ to the right hand side of \eqref{polya_fourier_original}.  Unfortunately, the dependence on $K$ in the error term in \eqref{polya_fourier_original} is too weak to be able to take $K$ this short. \par
To overcome this, we insert a smooth cutoff function $\omega(n)$ as described in Theorem \ref{lower_bound}, which gives us a better error term in \eqref{polya_fourier_original}. This modification, and a few applications of partial summation, essentially enable the above strategy to work, resulting in Theorem \ref{lower_bound} and Corollary \ref{magnitude_for_long_sums}. 

\section{Ingredients}

\subsection{Ingredients for the proofs of Theorems \ref{main_thm} and \ref{second_theorem} }
In this section, we gather a few technical tools, some of which we take from \cite{harper2023typicalsizecharacterzeta} without need for any modifications. The first of these is the following smooth partition of unity into functions which approximately localise their argument. We will use them to construct the ``conditioning" we spoke about before. It is important that these functions can be reasonably well approximated by their Taylor polynomials. 
\begin{fact4}\label{approximation}
Let $N \in \N$ be large, and $\delta > 0$ be small. There exist functions $g : \R \rightarrow \R$ (depending on $\delta$) and $g_{N+1} : \R \rightarrow \R$ (depending on $\delta$ and $N$) such that, if we define $g_{j}(x) = g(x - j)$ for all integers $|j| \leq N$, we have the following properties:
\begin{enumerate}
\item $\sum_{|j| \leq N} g_{j}(x) + g_{N+1}(x) = 1$ for all $x \in \R$;

\item $g(x) \geq 0$ for all $x \in \R$, and $g(x) \leq \delta$ whenever $|x| > 1$;

\item $g_{N+1}(x) \geq 0$ for all $x \in \R$, and $g_{N+1}(x) \leq \delta$ whenever $|x| \leq N$;

\item for all $l \in \N$ and all $x \in \R$, we have the derivative estimate $|\frac{d^{l}}{dx^{l}} g(x)| \leq \frac{1}{\pi (l+1)} (\frac{2\pi}{\delta})^{l+1}$.
\end{enumerate}
\end{fact4}
\begin{proof}
    See \cite[Approximation Result ~1]{harper2023typicalsizecharacterzeta}.
\end{proof}
\begin{remark}
In the ideal scenario, we could just impose our conditioning via the indicator functions on suitable events, instead of the above smooth approximation. The issue that one would encounter when trying to perform this procedure is that it is unclear how averages of characters conditioned in this way behave (for example, would the P\'olya-Vinogradov inequality hold if we only average over these weirdly-concocted sets?). On the other hand, things are a lot easier while working with polynomials in characters, where (after expanding) we can exploit their multiplicative structure and standard results. 
\end{remark}
Before we proceed with the statement and proofs of the main modifications of our paper, we recall the following useful fact about combinatorial sieves.

\begin{fact5}{Fundamental Lemma of the Combinatorial Sieve}\label{fundamental_lemma}\\
Let $\Lambda^+ = (\lambda_e^+)_{e\in \N}, \Lambda^-=(\lambda_e^-)_{e \in \N}$ be the combinatorial beta sieve of level $D$, let $\AA = (a_n)_{n \in \N}$ be a sequence of positive real numbers and let $0<g(d)<1$ be a multiplicative function such that 
\begin{equation*}
    \sum_{\substack{p\leq z\\ p\in \PP}}g(p)\log p = \kappa \log z+O(1)
\end{equation*}
for some constant $\kappa \geq 0$. Let $z \geq 2$ and $D\geq z^{9\kappa+1}$ and suppose that 
\begin{equation*}
    \prod_{w\leq p<z}(1-g(p))^{-1}\leq K\bigg(\frac{\log z}{\log w}\bigg)^{\kappa}.
\end{equation*}holds for all $2 \leq  w < z$ and some $K>1$. Define
\begin{equation*}
S(\AA,z):= \sum_{\substack{a_n \in \AA\\ p(n)>z}}a_n \hspace{10pt},   S^{+}(\AA,z)  : = \sum_{\substack{a_n \in \AA }}a_n(\sum_{e\mid n}\lambda^{+}_e), \hspace{10pt}S^{-}(\AA,z)  : = \sum_{\substack{a_n \in \AA }}a_n(\sum_{e\mid n}\lambda^{-}_e),\hspace{10pt} V(z) : = \prod_{p<z}(1-g(p)).
\end{equation*}Then, we have
\begin{equation*}
    S(\AA,z) \leq S^{+}(\AA,z)\leq XV(z)\{1+e^{9\kappa-s}K^{10}\}+ R^+(\AA,D),
\end{equation*}and 
\begin{equation*}
S(\AA,z) \geq    S^{-}(\AA,z)\geq XV(z)\{1-e^{9\kappa-s}K^{10}\}+ R^-(\AA,D),
\end{equation*}where $s :=\frac{\log D}{\log z}$ and 
\begin{equation*}
    R^{\pm}(\AA,D):= \sum_{\substack{d \mid P(z)\\d < D}}\lambda^{\pm}_dr_d(\AA), 
\end{equation*}where
\begin{equation*}
    r_d(\AA) := \sum_{\substack{ n \equiv 0 \text{ mod }d}}a_n- g(d)\sum_{n}a_n.
\end{equation*}
\end{fact5}

\begin{proof}
    See \cite[Theorem~6.9]{Friedlander_Iwaniec}. 
\end{proof}Instead of unpacking, justifying and explaining all of the above, we instead recommend the reader to consult \cite[Chapter~5,6]{Friedlander_Iwaniec} to track down all the definitions that seem unfamiliar. In our setting, we will be using the above for a sequence $\AA = \{a_n = 1, \forall n \leq x\}$, and the function  $g(p^k) = 1/p^k$ for all primes $p$ so that we have the sieve dimension $\kappa=1$ and we can take $K=2$. Furthermore, we can bound the remainders simply by  
\begin{equation*}
    |r_d(\AA)| =  \bigg|\bigg\lfloor\frac{x}{d}\bigg\rfloor -\frac{x}{d}\bigg|\leq 1,
\end{equation*}so that 
\begin{equation*}
    \big|R^{\pm}(\AA,D)\big| \leq \sum_{\substack{d<D}}1 =D. 
\end{equation*}
Throughout this paper the crucial role is played by a specific composite sieve. It is convenient to define it and note some of its properties now, so we do it in the result below. 

\begin{fact5}{Facts about the composite sieve}\label{facts_compositve_sieve}\\
    Let $\Lambda : = (\lambda_e)_{e <D}$ be an upper bound sieve which is a composition of a combinatorial upper bound beta sieve $\Lambda'= (\lambda_d')_{d \leq D_1}$ of sifting level $w = \exp\{(\log R)^{8/17}\}$ and sieve weights of support level $D_1 = R^{0.0049}$ and of Selberg sieve $\Lambda'' = (\lambda_d'')_{d \leq D_2}$ of sifting level $z=R^{0.0025}$ and sieve weights of support level $D_2 = R^{0.005}$. For such a sieve, we have that 
    \begin{equation}\label{sieve_principle}
        \sum_{e \mid r}\lambda_e \geq \I\{r \text{ is a prime}\},
    \end{equation}for any $r \in [R,2R]$,
    \begin{equation}\label{sieve_bound_1}
        \sum_{e \leq D }|\lambda_e| \ll \frac{R^{0.01}}{(\log R)^3},
    \end{equation}where $D = D_1D_2 \leq R^{0.01}$ is the level of support of weights of $\Lambda$ and 
    
    \begin{equation}\label{sieve_bound_2}
        \sum_{\substack{R \leq r \leq 2R\\ r \text{ odd}}}(\sum_{e \mid r}\lambda_e) \ll \frac{R}{\log R}.
    \end{equation} \end{fact5}
\begin{proof}
The first statement is a trivial consequence of the definition of being an upper bound sieve. The second statement follows on expanding the definition of the sieve weights of a composite sieve. We have
    \begin{equation*}
        \lambda_e = \sum_{[e_1,e_2]=e}\lambda_{e_1}'\lambda_{e_2}'' \implies |\lambda_e| \leq \big(\sum_{e_1 \mid e}|\lambda_{e_1}'|\big)(\sum_{e_2\mid e}|\lambda_{e_2}'|\big),
    \end{equation*}where $\lambda_{e_1}',\lambda_{e_2}''$ are sieve weights of $\Lambda', \Lambda''$ respectively.  As $\Lambda'$ is a combinatorial beta sieve we have $|\lambda_e'| \leq 1$, and from properties of $\Lambda''$ we have $|\lambda''_e|\leq d_3(e)$ (see \cite[Chapter~7]{Friedlander_Iwaniec}). Therefore, it follows that
    \begin{equation*}
        \sum_{e \leq D}|\lambda_e| \leq \sum_{e \leq D}d(e)d_4(e) \leq \sum_{e \leq D}  d_4^2(e) \ll D (\log D)^{15}\ll R^{0.0099}(\log R)^{15} \ll \frac{R^{0.01}}{(\log R)^3},
    \end{equation*}where we used a well-known fact about divisor functions \cite[Exercise~2.1.18]{Montgomery_Vaughan_2006}. We can see that \eqref{sieve_bound_2} is true by separating the $w$-rough $r$ and applying Cauchy--Schwarz inequality to the sum over $r$ with $p(r) \leq w.$ 
    \begin{align*}
                &\sum_{\substack{R \leq r \leq 2R\\ r \text{ odd}}}(\sum_{e \mid r}\lambda_e) \leq         \sum_{\substack{R \leq r \leq 2R\\ w- \text{rough}}}(\sum_{e \mid r}\lambda_e)+\sum_{\substack{R \leq r \leq 2R\\ p(r)\leq w}}(\sum_{e \mid r}\lambda_e)\leq \sum_{\substack{R \leq r \leq 2R}}(\sum_{e \mid r}\lambda_e'') + \sum_{\substack{R \leq r \leq 2R\\ p(r)\leq w}}(\sum_{e \mid r}\lambda_e) \\
                &\ll\frac{R}{\log z} + \lp(\sum_{\substack{R \leq r \leq 2R\\ p(r) \leq w}}(\sum_{e \mid r}\lambda_e')\rp)^{1/2}\lp(\sum_{\substack{R \leq r \leq 2R\\ p(r) \leq w}}(\sum_{e \mid r}\lambda_e')(\sum_{e \mid r }\lambda_e'')^2\rp)^{1/2},
    \end{align*}where in the second inequality we used the fact that the sieve weights of the beta sieve of sifting level $w$ are supported on the divisors of  $\prod_{p<w}p$, and in the last line we used the Cauchy--Schwarz inequality and properties of the Selberg sieve. Then, by the previous fact about $|\lambda_e''|$ and our choice of parameters we have
\begin{equation*}
     \lp(\sum_{\substack{R \leq r \leq 2R\\   p(r) \leq w}}(\sum_{e \mid r}\lambda_e')(\sum_{e \mid r}\lambda_e'')^2\rp)^{1/2} \leq \lp(\sum_{\substack{R \leq r \leq 2R\\ }}d_4(r)^3\rp)^{1/2} \ll \bigg(R(\log R)^{63}\bigg)^{1/2}.
\end{equation*}To estimate the remaining sum over $r$ with $p(r) \leq w$ we use Sieve Theory Fact \ref{fundamental_lemma}, which we can do since $D_1\geq w^{10}$, so that 
\begin{equation*}
    \sum_{\substack{R \leq r \leq 2R\\ p(r) \leq w}}(\sum_{e \mid r}\lambda_e') \leq \sum_{R \leq r \leq 2R}(\sum_{e\mid r}\lambda_e') -\sum_{\substack{R \leq r \leq 2R \\ p(r)>w}}1 \ll \frac{R}{\log w}e^{-\frac{\log D_1}{\log w}}+D_1 \ll \frac{R }{\log w}e^{-\frac{\log D_1}{\log w}}.
\end{equation*}Collecting the bounds gives us 
\begin{equation*}
  \sum_{\substack{R \leq r \leq 2R\\ r \text{ odd}}}(\sum_{e\mid r}\lambda_e)  \ll \frac{R}{\log z}+\lp(\frac{R}{\log w}e^{-\frac{\log D_1}{\log w}}\rp)^{1/2}\lp(R(\log R)^{63}\rp)^{1/2}\ll \frac{R}{\log R},
\end{equation*}which recalling our choices of $w,D_1$ is exactly what we needed for \eqref{sieve_bound_2}.
 \end{proof}

Finally, we come to the following fact, which by \eqref{sieve_principle} and rewriting the sum for prime $r$, gives us the upper bound for the second moment of the (short enough) sums of Legendre symbols in terms of the second moment of the same sum of the extended Rademacher RMFs. Crucially, the bound involves upper bound sieve weights. 

\begin{fact1}{(Harper, \cite[Number Theory Result~3]{harper2022notecharactersumsshort})}\label{nt_fact}\\
    Let $f^{*}(n)$ be an extended Rademacher random multiplicative function and let $\lambda_e$ be the sieve weights described in Sieve Theory Fact \ref{facts_compositve_sieve}. Then, uniformly for any large $R, N \leq R$ and any complex coefficients $(c_n)_{n \leq N}$ we have 
    $$\frac{\log R}{R}\sum_{\substack{R \leq r \leq 2R\\ r \text{ odd}}}\big(\sum_{e \mid r}\lambda_e\big)\left|\sum_{\square \nmid s \leq N}(\tfrac{s}{r})\sum_{\substack{n \leq N \\ \text{sf}(n)=s}}c_n\right|^2 \ll \E\left|\sum_{n \leq N}c_nf^{*}(n)\right|^2 + \frac{1}{R^{0.99}}\left(\sum_{n \leq N}|c_n|\sqrt{\text{sf}(n)}\right)^2,$$ where $\text{sf}(n)$ denotes the squarefree part of $n$.
\end{fact1}
\begin{proof}
This is \cite[Number Theory Result~3]{harper2022notecharactersumsshort}, with exception of using different sieve weights. Using the facts collected in Sieve Theory Fact \ref{facts_compositve_sieve} the proof follows without changes.  
\end{proof}
As the proofs of the following key ingredients are inspired by the proof of the Number Theory Fact \ref{nt_fact}, we choose this point to discuss the first of the modifications we make compared to previous work. When this result appeared in \cite{harper2022notecharactersumsshort}, it was enough to upper bound the sum over primes by a sum over the integers with some simple Selberg sieve weights (coming from \cite[Section~3.2]{Montgomery_Vaughan_2006}) attached. If we try to carry out some of the analysis in this paper with this choice of sieve weights, we encounter difficulties in the proof of our main tool, Proposition \ref{deterministic_to_random}. We explain more about where these issues come from in the proof of that Proposition. To deal with them, we choose to work with the composite sieve of Sieve Theory Fact \ref{facts_compositve_sieve}. Very roughly, we make this modification because the combinatorial component of the sieve weights makes it easier for us to remove the numbers which have at least one very small prime factor. \par

We now turn our attention to the main tools of this paper, which account for the differences between our setup and that of \cite{harper2023typicalsizecharacterzeta}. The first of these is the following (sieve weighted) even moments estimate for character sums, which we will use to deal with the error terms coming from approximating functions of Approximation Result \ref{approximation} by their Taylor polynomials. Reflecting the lack of perfect orthogonality, our error terms are worse than the ones appearing in the corresponding results in other works \cite[Lemma~1]{harper2023typicalsizecharacterzeta}, \cite[Lemma~2]{harper2019partitionfunctionriemannzeta}. Additionally, in the proof we deal with coprimality issues arising from upper bounding sieve weighted sums over odd integer instead of prime averages, which is crucial for our further arguments.
\begin{lemma}\label{even_moment_estimate}{Even moments estimate}\\
 Let $x \geq 1$, and let $(c(n))_{n \leq x}$ be any complex numbers. Let $\mathcal{P}'$ be any finite set of primes, let $\mathcal{Q}$ be any (non-empty) set consisting of some elements of $\mathcal{P}'$ and their squares, and write $U := \max\{q \in \mathcal{Q}\}$. Finally, let $Q((\tfrac{.}{r})) := \sum_{q \in \mathcal{Q}} \frac{a(q) (\tfrac{q}{r})}{\sqrt{q}}$, where we redefine $(\tfrac{q}{r}):=1$ for any integer square $q$ and any $r$ , and $a(q)$ are any complex numbers satisfying $|a(q)| \leq 1$. Then, for any $k \in \N$ such that $xU^k< R^{99/200},$ we have   
    \begin{align*}
       &\frac{\log R}{R}\sum_{\substack{R \leq r \leq 2R\\ r \text{ odd}}}(\sum_{e \mid r}\lambda_e)\Biggl|\sum_{\substack{n \leq x\\ \square \nmid n}} c(n) (\tfrac{n}{r}) \Biggr|^{2} |Q((\tfrac{.}{r}))|^{2k}\\
       &\ll \bigg(\sum_{\square \nmid n \leq x}|c(n)|^2d_3(n)\bigg)\bigg(\bigg(16(4k-1)\sum_{\substack{p \in \mathcal{Q}\\ }}\frac{|a(p)|^2}{p}\bigg)^{k} + O\big((2.2\log \log U)^{2k}\big)\bigg),
    \end{align*}where  $\Lambda =(\lambda_d)_d$ is the composite sieve as described in Sieve Theory Fact \ref{facts_compositve_sieve}. We also have 
    \begin{equation*}
        \E \big|\sum_{n \leq x}c(n)f(n)|^2|Q(f)|^{2k}\ll \bigg(\sum_{\square \nmid n \leq x}|c(n)|^2d_3(n)\bigg)\bigg(\bigg(4(4k-1)\sum_{\substack{p \in \mathcal{Q}\\ }}\frac{|a(p)|^2}{p}\bigg)^k+O\big((2.2\log \log U)^{2k}\big)\bigg),
    \end{equation*}for $f$ the Rademacher RMF. 
\end{lemma}
\begin{proof}
Before we proceed with a more detailed argument, we separate upper bound contributions coming from the squares which are elements of $\mathcal{Q}$:
    \begin{align*}
        &\hspace{15pt}\frac{\log R}{R}\sum_{\substack{R \leq r \leq 2R\\r \text{ odd}}} (\sum_{e \mid r}\lambda_e)\bigg|\sum_{\substack{\square \nmid n \leq x}}c(n)(\tfrac{n}{r})\bigg|^2|Q((\tfrac{.}{r}))|^{2k}\\
        &\ll \frac{\log R}{R}\sum_{\substack{R \leq r \leq 2R\\ r \text{ odd}}}(\sum_{e \mid r }\lambda_e)\bigg|\sum_{\substack{\square \nmid n \leq x}}c(n)(\tfrac{n}{r})\bigg|^2\bigg|\sum_{\substack{q \in \mathcal{Q}\\ q \in \PP'}}\frac{a(q)(\tfrac{q}{r})}{\sqrt{q}}+O(\log \log U+1)\bigg|^{2k}\\
        &\ll \frac{\log R}{R}\sum_{\substack{R \leq r \leq 2R\\ r \text{ odd}}}(\sum_{e \mid r }\lambda_e)\bigg|\sum_{\substack{\square \nmid n \leq x}}c(n)(\tfrac{n}{r})\bigg|^22^{2k}\bigg(\bigg|\sum_{\substack{q \in \mathcal{Q}\\ q \in \PP'}}\frac{a(q)(\tfrac{q}{r})}{\sqrt{q}}\bigg|^{2k} + O\big((1.1\log \log U)^{2k}\big)\bigg),
    \end{align*}where we used the second Mertens' estimate and $|a(q)| \leq 1$. Performing this separation before further calculations is a subtlety that significantly simplifies the later stages of the argument. By Number Theory Fact \ref{nt_fact} and orthogonality of Rademacher RMFs on squarefree numbers, we upper bound the contributions of the square elements of $\mathcal{Q}$ by
    \begin{align*}
        &\hspace{15pt}(2.2\log \log U)^{2k}\frac{\log R}{R}\sum_{\substack{R \leq r \leq 2R \\ r \text{ odd}}}(\sum_{e \mid r }\lambda_e)\bigg|\sum_{\square\nmid n \leq x}c(n)(\tfrac{n}{r})\bigg|^2 \\
        &\ll (2.2\log \log U)^{2k} ((\sum_{\square \nmid n \leq x}|c(n)|^2)+ \frac{x^2}{R^{0.99}}(\sum_{\square \nmid n \leq x}|c(n)|^2))\\
        &\ll (2.2 \log \log U)^{2k}(\sum_{\square \nmid n \leq x}|c(n)|^2),
    \end{align*}where in the second line we used the Cauchy--Schwarz inequality and $x^2 \ll R^{0.99}$. To bound contributions coming from the primes of $\mathcal{Q}$, we proceed in a way motivated by the proof of \cite[Number Theory Result~3]{harper2022notecharactersumsshort} and \cite[Lemma~2]{harper2019partitionfunctionriemannzeta}.  We rewrite them as 
    \begin{align}\label{contributions_of_primes}
        2^{2k}\frac{\log R}{R}\sum_{\substack{R \leq r \leq 2R\\ r \text{ odd}}}(\sum_{e \mid r}\lambda_e)\bigg|\sum_{\square \nmid s \leq xU^k}(\tfrac{s}{r})\sum_{\substack{u \leq xU^k\\ \text{sf}(u) = s}}\sum_{\substack{nm= u\\\square \nmid n \leq x \\ m\leq U^k}}\frac{c(n)a(m)}{\sqrt{m}}\I\{(m,r)=1\}\bigg|^2,
    \end{align}where
    \begin{equation*}
        a(m):= \sum_{\substack{q_1,...,q_k \in \mathcal{Q}\\q_1,...,q_k \in \PP'}}\mathbb{I}\{\prod q_i=m\} \prod_{i=1}^k a(q_i). 
    \end{equation*}This is true, because if $(\tfrac{s}{r})\neq 0$ but $(\tfrac{u}{r})= 0$, knowing that $\square \nmid n$, we must have $(m,r)\neq 1$. We expand the square and get
    \begin{align*}
        &\hspace{15pt}2^{2k}\frac{\log R}{R}\sum_{\substack{R \leq r \leq 2R \\ r \text{ odd}}}(\sum_{e\mid r}\lambda_e)\sum_{\square \nmid s_1, s_2\leq xU^k}(\tfrac{s_1s_2}{r})\big(\sum_{\substack{u_1 \leq xU^k\\ \text{sf}(u_1)=s_1}}\sum_{\substack{n_1m_1=u_1\\\square \nmid n_1 \leq x\\m_1 \leq U^k}}\frac{c(n_1)a(m_1)}{\sqrt{m_1}}\I\{(m_1,r)=1\}\big)\\
        &\times\overline{\big(\sum_{\substack{u_2 \leq xU^k\\ \text{sf}(u_2)=s_2}}\sum_{\substack{n_2m_2=u_2\\\square \nmid n_2 \leq x\\m_2 \leq U^k}}\frac{c(n_2)a(m_2)}{\sqrt{m_2}}\I\{(m_2,r)=1\}\big)}.
    \end{align*}We deal with cases $s_1= s_2$ and $s_1 \neq s_2$ separately. In the first case, we use \eqref{sieve_bound_2} and the triangle inequality to bound it in terms of expectations of Rademacher RMFs
    \begin{align}\label{s_1_is_s_2}\
        &\ll2^{2k}\frac{\log R}{R}\sum_{\substack{R \leq r \leq 2R\\r \text{ odd}}}(\sum_{e \mid r}\lambda_e)\sum_{\square \nmid s \leq xU^k}\bigg(\sum_{\substack{u \leq xU^k\\\text{sf}(u)=s}}\sum_{\substack{nm =u\\\square \nmid n \leq x \\ m \leq U^k}}\bigg|\frac{c(n)a(m)}{\sqrt{m}}\bigg|\bigg)^2 \nonumber\\ 
        &\ll 4^k \E\bigg|\sum_{\square \nmid n \leq x}|c(n)|f(n)\bigg|^2\bigg|\sum_{\substack{p \in \mathcal{Q}\\}}\frac{|a(p)|f(p)}{\sqrt{p}}\bigg|^{2k},
        \end{align}since 
        \begin{align*}
            &\hspace{15pt}\E \bigg|\sum_{\square \nmid n \leq x}|c(n)|f(n)\bigg|^2\bigg|\sum_{p \in \mathcal{Q}}\frac{|a(p)|f(p)}{\sqrt{p}}\bigg|^{2k} \\ 
            &=\sum_{\square \nmid s \leq xU^k}\bigg(\sum_{\substack{u \leq xU^k \\ \text{sf}(u) =s}}\sum_{\substack{nm = u \\ \square \nmid n \leq x \\ m \leq U^k}}\frac{|c(n)|\sum_{p_1,...,p_k \in \mathcal{Q}}\I\{\prod_{i=1}^k p_i=m\}\prod_{i=1}^k|a(p_i)|}{\sqrt{m}}\bigg|\bigg)^2.
        \end{align*}Here we used orthogonality of Rademacher RMFs on squarefree numbers. By Cauchy--Schwarz inequality \eqref{s_1_is_s_2} is 
        \begin{align*}
        &\ll 4^k\sqrt{\E\bigg|\sum_{\square \nmid n \leq x}|c(n)|f(n)\bigg|^4}\sqrt{\E\Biggl|\sum_{\substack{p \in \mathcal{Q}\\}}\frac{|a(p)|f(p)}{\sqrt{p}}\Biggr|^{4k}}\\ \nonumber
        &\ll \bigg(\sum_{\square \nmid n \leq x}|c(n)|^2d_3(n)\bigg)\bigg(4(4k-1)\sum_{\substack{p \in \mathcal{Q}\\ }}\frac{|a(p)|^2}{p}\bigg)^k, \nonumber
    \end{align*}by the hypercontractive inequality for Rademacher RMFs \cite[Probability Fact~1]{Harper2019_moments_2} applied to both means in the last line. To deal with $s_1 \neq s_2$, we exploit cancellations coming from character sums over intervals. By the triangle inequality, we can bound their contributions to \eqref{contributions_of_primes} by 
    \begin{align*}
      &\ll 2^{2k}  \sum_{\substack{\square \nmid s_1, s_2 \leq xU^k\\ s_1 \neq s_2}}\bigg(\sum_{\substack{u_1 \leq xU^k\\ \text{sf}(u_1)=s_1}}\sum_{\substack{n_1m_1=u_1\\\square \nmid n_1 \leq x\\m_1 \leq U^k}}\bigg|\frac{c(n_1)a(m_1)}{\sqrt{m_1}}\bigg|\bigg)\bigg(\sum_{\substack{u_2 \leq xU^k\\ \text{sf}(u_2)=s_2}}\sum_{\substack{n_2m_2=u_2\\\square \nmid n_2 \leq x\\m_2 \leq U^k}}\bigg|\frac{c(n_2)a(m_2)}{\sqrt{m_2}}\bigg|\bigg)\\
      &\times \frac{\log R}{R}\sum_{e <D}|\lambda_e|\bigg|\sum_{\substack{R \leq r \leq 2R \\ e \mid r \\ r \text{ odd}}}(\tfrac{s_1s_2}{r})\I\{(m_1,r)=1, (m_2,r)=1\}\bigg|\\
      &=2^{2k}  \sum_{\substack{\square \nmid s_1, s_2 \leq xU^k\\ s_1 \neq s_2}}\bigg(\sum_{\substack{u_1 \leq xU^k\\ \text{sf}(u_1)=s_1}}\sum_{\substack{n_1m_1=u_1\\\square \nmid n_1 \leq x\\m_1 \leq U^k}}\bigg|\frac{c(n_1)a(m_1)}{\sqrt{m_1}}\bigg|\bigg)\bigg(\sum_{\substack{u_2 \leq xU^k\\ \text{sf}(u_2)=s_2}}\sum_{\substack{n_2m_2=u_2\\\square \nmid n_2 \leq x\\m_2 \leq U^k}}\bigg|\frac{c(n_2)a(m_2)}{\sqrt{m_2}}\bigg|\bigg)\\
      &\times \frac{\log R}{R}\sum_{e <D}|\lambda_e|\bigg|\sum_{\substack{R \leq r \leq 2R \\ e \mid r \\ r \text{ odd}}}(\tfrac{s_1s_2}{r})(\sum_{d_1 \mid (m_1,r)}\mu(d_1))(\sum_{d_2 \mid (m_2,r)}\mu(d_2))\bigg|\\
      &\ll 2^{2k}  \sum_{\substack{\square \nmid s_1, s_2 \leq xU^k\\ s_1 \neq s_2}}\bigg(\sum_{\substack{u_1 \leq xU^k\\ \text{sf}(u_1)=s_1}}\sum_{\substack{n_1m_1=u_1\\\square \nmid n_1 \leq x\\m_1 \leq U^k}}\bigg|\frac{c(n_1)a(m_1)}{\sqrt{m_1}}\bigg|\bigg)\bigg(\sum_{\substack{u_2 \leq xU^k\\ \text{sf}(u_2)=s_2}}\sum_{\substack{n_2m_2=u_2\\\square \nmid n_2 \leq x\\m_2 \leq U^k}}\bigg|\frac{c(n_2)a(m_2)}{\sqrt{m_2}}\bigg|\bigg)\\
      &\times \frac{\log R}{R}\sum_{e <D}|\lambda_e|\sum_{\substack{\square \nmid d_1\mid m_1 \\ \square \nmid d_2 \mid m_2}}\bigg|\sum_{\substack{R \leq r \leq 2R \\ \text{lcm}(e,d_1,d_2) \mid r \\ r \text{ odd}}}(\tfrac{s_1s_2}{r})\bigg|\\
      &\ll 2^{4k} \frac{xU^k }{R^{0.99}}\bigg(\sum_{\square \nmid s \leq xU^k}\sum_{\substack{u \leq xU^k \\ \text{sf}(u) = s}}\sum_{\substack{nm = u \\ \square \nmid n \leq x \\ m \leq U^k}}\bigg|\frac{c(n)a(m)}{\sqrt{m}}\bigg|\bigg)^2
      \ll 2^{4k} \frac{(xU^k)^2}{R^{0.99}}\sum_{\square \nmid s \leq xU^k}\bigg(\sum_{\substack{u \leq xU^k \\ \text{sf}(u) = s}}\sum_{\substack{nm = u \\ \square \nmid n \leq x \\ m \leq U^k}}\bigg|\frac{c(n)a(m)}{\sqrt{m}}\bigg|\bigg)^2
    \end{align*}where in the second to last step we used the P\'olya-Vinogradov inequality to bound the sum over $r$, the fact that $m_1,m_2$ have at most $k$ distinct prime factors and \eqref{sieve_bound_1}. In the last inequality we used the Cauchy--Schwarz inequality.  Finally, recall that by assumption we have $xU^k< R^{99/200}$ and the remaining bound matches that of \eqref{s_1_is_s_2} up to the factor of $2^{2k}$. Therefore, we can upper bound the above by 
    \begin{equation*}
        \ll \bigg(\sum_{\square \nmid n \leq x}|c(n)|^2d_3(n)\bigg)\bigg(\bigg(16(4k-1)\sum_{\substack{p \in \mathcal{Q}\\ p \in \PP'}}\frac{|a(p)|^2}{p}\bigg)^{k} + O\big((2.2\log \log U)^{2k}\big)\bigg).
    \end{equation*}For the random version of the even moment estimate we can follow the same strategy while separating contributions of the quadratic elements of $\mathcal{Q}$ and the rest follows in the same way as \eqref{s_1_is_s_2}.

\end{proof}
\begin{remark}
When $|c(n)|\leq 1,$ the relevant case for Theorem \ref{main_thm} and many other applications, we can give a comparable bound without having to resort to the hypercontractive inequality at all the steps. Indeed, if one wanted to use our tools and approach to study the full Legendre symbol sums (not restricted to squarefree $n$), we do not have the hypercontractive inequality for the corresponding RMFs (completely multiplicative Rademacher). Fortunately, the short Dirichlet polynomials which are used in our conditioning should remain the same, so one could use the same strategy as above and we can deal with the expectation 
    \begin{equation*}
        \E |\sum_{n \leq x}c(n)f^*(n)|^4 = \sum_{\substack{n_1,n_2,n_3,n_4\leq x \\ n_1n_2n_3n_4 = \square} }c(n_1)c(n_2)\overline{c(n_3)c(n_4)} \leq \sum_{\substack{n_1,n_2,n_3,n_4\leq x \\ n_1n_2n_3n_4 = \square} }1 \leq \sum_{m^2 \leq x^4}d_4(m^2) = \sum_{m \leq x^2}d_4(m^2),
    \end{equation*}which can be bounded for example by
    \begin{equation*}
        \ll x^2(\log x)^{99},
    \end{equation*}using the fact that $d_4(m^2)\leq d_{100}(m)$. On the other hand, the way we deal with the error term coming from coprimality will need to be slightly different as we will need to attach a divisor function of $n$ to the bound, but this should not cause massive issues. \par
    Additionally, note that it would be fine if we had that $|a(q)| \leq c$ for some constant $c>1$, but it will be reflected in the size of the constant in the big $O$ term above.  
\end{remark}Finally, we prove a variant of \cite[Proposition~1]{harper2023typicalsizecharacterzeta} for Legendre symbols and Rademacher RMFs. This is the focal point of this paper, as it builds a bridge between deterministic and random averages that we are working with. The proof of it is the main reason for introducing the composite sieve in our work. 
\begin{proposition}\label{deterministic_to_random}{Legendre symbols behave like the random model}\\
Let the functions $g_j$ with parameters $N,\delta$, be as in Approximation Result \ref{approximation}. Suppose that $1 \leq x \ll R^{0.49}, |c(n)| \leq 1.$ Furthermore, let $P$ be large, and let $Y \in \N$ be such that $ x P^{10000(Y/\delta)^2\log(N \log P)}<R^{99/200}.$ Let $f(n)$ denote the Rademacher random multiplicative function. Then, for any indices $-N \leq j(1),...,j(Y) \leq N+1$ and for any sequence $$(a_1(p))_{p \in \PP},(a_1(p^2))_{p \in \PP},...(a_Y(p))_{p \in \PP},(a_Y(p^2))_{p \in \PP}$$ of complex numbers having absolute values $\leq 1,$ we have 
    \begin{align*}
        &\E^r\prod_{i=1}^Y g_{j(i)}\bigg(\Re\big(\sum_{p \leq P}\frac{a_i(p)(\tfrac{p}{r})}{\sqrt{p}}+ \frac{a_i(p^2)}{p}\big)\bigg)\bigg|\sum_{\substack{n \leq x\\ \square \nmid n}}c(n)(\tfrac{n}{r})\bigg|^{2}\\
        &\ll\E \prod_{i=1}^Y g_{j(i)}\bigg(\Re\big(\sum_{p \leq P}\frac{a_i(p)f(p)}{\sqrt{p}}+ \frac{a_i(p^2)}{p}\big)\bigg)\bigg|\sum_{\substack{n \leq x\\ \square \nmid n}}c(n)f(n)\bigg|^{2} +\\ 
        &+ \bigg(\frac{PN}{\delta} \bigg)^{10000 (Y/\delta)^2\log(N\log P)}\frac{x}{\exp\{\frac{(\log R)^{8/17}}{2}\}}+\frac{x}{(N \log P)^{Y(1/\delta^2)}}
    \end{align*}
\end{proposition}
\begin{proof}
Since $g_j(x)$ are positive for all $j$, by \eqref{sieve_principle} we can attach upper bound sieve weights and pass from the average over primes $r$ on the left hand side, to sieve-weighted sum over odd integers. We choose the sieve $\Lambda$ of Sieve Theory Fact \ref{facts_compositve_sieve}. For purposes of lightening notation we shall abstain from using the exact values of the parameters $w, z, D_1, D_2, D$ used in that result, and keep them in this form until the end of the proof.  We proceed with this choice to get 
\begin{align*}
        &\hspace{15pt}\E^r\prod_{i=1}^Y g_{j(i)}\bigg(\Re(\sum_{p \leq P}\frac{a_i(p)(\tfrac{p}{r})}{\sqrt{p}}+ \frac{a_i(p^2)}{p}\bigg)\bigg|\sum_{\substack{n \leq x\\ \square \nmid n}}c(n)(\tfrac{n}{r})\bigg|^{2}\\
        &\ll \frac{\log R}{R}\sum_{\substack{R \leq r \leq 2R\\ r \text{ odd }}}\Biggl(\sum_{e \mid r}\lambda_e\Biggr)\prod_{i=1}^Yg_{j(i)}\Biggl(\Re(\sum_{p \leq P}\frac{a_i(p)(\tfrac{p}{r})}{\sqrt{p}}+\frac{a_i(p^2)}{p})\Biggr)\bigg|\sum_{\substack{n \leq x\\ \square \nmid n}}c(n)(\tfrac{n}{r})\bigg|^{2}.
    \end{align*}From Approximation Result \ref{approximation}, property (4), for any $S \in \N$ we can write $g_j(x) = \tilde{g}_j(x)+r_j(x)$ where $\tilde{g}_j$ is a polynomial of degree $2S-1$ coming from the Taylor expansion of $g_j$ around $0$ and 
    \begin{equation*}
        |r_j(x)| \leq \frac{|x|^{2S}}{(2S!)}\sup_{|y|\leq |x|}\Biggl| \frac{d^{2S}}{dy^{2S}}g_j(y)\Biggr| \ll \frac{N|2\pi x/\delta|^{2S}}{\delta S(2S)!},
    \end{equation*}where factor $N$ comes from the possibility of $j=N+1$. We first deal with the polynomial parts of the product of $g_j$'s 
    \begin{equation*}
       \frac{\log R}{R} \sum_{\substack{R \leq r \leq 2R\\ r \text{ odd }}}\Biggl(\sum_{e \mid r}\lambda_e\Biggr)\prod_{i=1}^Y\tilde{g}_{j(i)}\bigg(\Re(\sum_{p \leq P}\frac{a_i(p)(\tfrac{p}{r})}{\sqrt{p}}+\frac{a_i(p^2)}{p}\bigg)\Biggl|\sum_{\substack{n \leq x \\ \square \nmid n}}c(n)(\tfrac{n}{r})\Biggr|^2.
    \end{equation*}Regardless of what it is exactly, the above is a polynomial in $\{(\tfrac{p}{r}), p \leq P\}$ and the goal is to match it up with the corresponding polynomial on the random side. Therefore, we estimate its average behaviour by understanding the average behaviour of each of the $\ll P^{2SY}$ monomials $\prod_j (\tfrac{p_j}{r})$
    \begin{equation}\label{single_monomial}
    a_{\prod_jp_j}    \sum_{\substack{R \leq r \leq 2R\\r \text{ odd }}}\Biggl(\sum_{e \mid r}\lambda_e\Biggr) \prod_{j}(\tfrac{p_j}{r})\Biggl|\sum_{\substack{n \leq x\\\square \nmid n}}c(n)(\tfrac{n}{r})\Biggr|^2,
    \end{equation}where $a_{\prod_j p_j}$ is the coefficient that comes out of the product of polynomials in a natural way. Note that each product $\prod_jp_j$ appears as a monomial more than once, so we consider each appearance separately to avoid complications. At this time, it is also convenient to note a bound on $|a_{\prod_jp_j}|$. Since (in the polynomial) the Legendre symbol $(\tfrac{p}{r})$ is always accompanied by a factor of $p^{-1/2}$, using Approximation Result \ref{approximation} property (4) we have 
    \begin{equation}\label{bound_on_coefficients}
        |a_{\prod_jp_j}| \ll \prod_j p_j^{-1/2} \bigg(\frac{2\pi N}{\delta}\bigg)^{2SY},
    \end{equation}where the $N$ factors come from the fact that all $\tilde{g}$ in the product might come from $g_{N+1}$.
On expanding the square in \eqref{single_monomial} we can see a sum over $n_1,n_2\leq x$ appears. As in the previous appearances of similar frameworks, we analyse the above expression by considering whether $\prod_j p_j n_1n_2$ is a perfect square or not.  If it is, we will say that a tuple $(n_1,n_2)$ of two squarefree numbers $n_1,n_2 \leq x$ is $\prod_jp_j$-Good and denote the set of $\prod_j p_j$-Good tuples as $G(\prod_jp_j)$. Since $n_1,n_2$ are squarefree, for each $n_1 \leq x$ there is at most one $n_2 \leq x$ such that the tuple is good, which gives us a natural bound 
    \begin{equation*}
       | G(\prod_{j}p_j)| \leq x,
    \end{equation*}for any $\prod_j p_j$.  \par
    First, we deal with the case when $(n_1,n_2) \notin G(\prod_jp_j)$, to show that contribution of these can be absorbed into the error term. Since $|c(n)| \leq 1$ we can bound them by
    \begin{align*}
         &\hspace{15pt}|a_{\prod_jp_j}|   \frac{\log R}{R}\sum_{\substack{R \leq r \leq 2R \\ r \text{ odd }}}\lp(\sum_{e \mid r} \lambda_e\rp) \sum_{(n_1,n_2) \notin G(\prod_j p_j)}c(n_1)\overline{c(n_2)}\lp(\frac{n_1n_2\text{sf}(\prod_j p_j)}{r}\rp) \\
    &\ll |a_{\prod_jp_j}|  \frac{\log R}{R}\sum_{e < D}|\lambda_e|  \sum_{(n_1,n_2) \notin G(\prod_j p_j)}\lp|\sum_{\substack{R \leq r \leq 2R \\e \mid r, r \text{ odd }}}\lp(\frac{n_1n_2\text{sf}(\prod_j p_j)}{r}\rp)\rp|  \\
    &\ll P| a_{\prod_jp_j}  |\frac{ x^3\sqrt{\prod p_j}}{R}(\log R)^2\sum_{e < D}|\lambda_e|\ll P|a_{\prod_jp_j}|\frac{x^3\sqrt{\prod_jp_j}}{R^{0.99}},
    \end{align*}using \eqref{sieve_bound_1} and P\'olya-Vinogradov inequality in the last steps. The factor of $P$ comes from upper bounding $\log(\text{sf}(\prod_jp_j))$ coming from the P\'olya-Vinogradov inequality by $\log \prod_{p \leq P}p$ and the prime number theorem. Using \eqref{bound_on_coefficients}, we can bound the contributions of the above uniformly in the products $\prod_j p_j$ by
    \begin{equation}\label{error_notproductgood}
        \ll P\big(\frac{2\pi N}{\delta} \big)^{2SY}\frac{x^3}{R^{0.99}},
    \end{equation}Summing over all the (possibly not distinct) monomials we bound the total contributions of tuples  $(n_1,n_2) \notin G(\prod_j p_j)$ for all $\prod_j p_j$ by
    \begin{equation}\label{not_product_good_total}
      \ll  P^{2SY+1}\big(\frac{2\pi N}{\delta} \big)^{2SY}\frac{x^3}{R^{0.99}} = \big(\frac{2\pi PN}{\delta} \big)^{2SY+1}\frac{x^3}{R^{0.99}}.
    \end{equation}\newline
    Now, we deal with the terms when $(n_1,n_2) \in G(\prod_jp_j)$. We have, for any $\prod_j p_j$
    \begin{align}\label{deterministic_split}
     &a_{\prod_jp_j} \frac{\log R}{R} \sum_{\substack{R \leq r \leq 2R \\ r \text{ odd }}}\Biggl(\sum_{e \mid r}\lambda_e\Biggr)\sum_{(n_1,n_2) \in G(\prod_jp_j)}c(n_1)\overline{c(n_2)}\lp(\frac{\prod_jp_jn_1n_2}{r}\rp) \nonumber \\
    &=a_{\prod_jp_j} \frac{\log R}{R}    \sum_{(n_1,n_2) \in G(\prod_jp_j)}c(n_1)\overline{c(n_2)} \sum_{\substack{R \leq r \leq 2R\\  r \text{odd}}}\I\{(\prod_j p_jn_1n_2,r)=1)\}(\sum_{e \mid r}\lambda_e) \nonumber\\ 
    &= a_{\prod_jp_j} \frac{\log R}{R}    \sum_{(n_1,n_2) \in G(\prod_jp_j)}c(n_1)\overline{c(n_2)}\sum_{\substack{R \leq r \leq 2R\\  r \text{odd}}}(\sum_{e \mid r}\lambda_e)\\
    &- a_{\prod_jp_j} \frac{\log R}{R}    \sum_{(n_1,n_2) \in G(\prod_jp_j)}c(n_1)\overline{c(n_2)}\sum_{\substack{R \leq r \leq 2R\\  r \text{ odd}}}\I\{(\prod_j p_jn_1n_2,r)\neq 1)\}(\sum_{e \mid r}\lambda_e). \nonumber
    \end{align}As mentioned, we want to upper bound the contributions of the averages of polynomials on the deterministic side by those of the Rademacher RMFs.  The line of attack is to match up those contributions (this is \eqref{deterministic_split}) with the expectations of the corresponding polynomial part on the random side,  up to an error of smaller order (the last line). Hence, our goal is to bound
    \begin{align*}
        &a_{\prod_jp_j} \frac{\log R}{R}    \sum_{(n_1,n_2) \in G(\prod_jp_j)}c(n_1)\overline{c(n_2)}\sum_{\substack{R \leq r \leq 2R\\  r \text{odd}}}\I\{(\prod_j p_jn_1n_2,r)\neq 1)\}(\sum_{e \mid r}\lambda_e)
        \end{align*}and show that after summing over all the (possibly not distinct) monomials $\prod_j p_j$ the contributions remain small. This is
        \begin{equation}\label{goodtuples_coprimality_error}
        \ll |a_{\prod_jp_j}| \frac{\log R}{R}    \sum_{\square \nmid n_1 \leq x}\sum_{\substack{R \leq r \leq 2R\\  r \text{odd}}}\I\{(\prod_j p_jn_1,r)\neq 1)\}(\sum_{e \mid r}\lambda_e),
    \end{equation} Here we used $|c(n)|\leq 1$ and the fact that if $(n_1,n_2) \in G(\prod_jp_j)$ then $\I\{(\prod_jp_jn_1n_2,r)\neq 1\} = \I\{(\prod_jp_jn_1,r)\neq 1\} $, to get rid of any mention of $n_2$. This is true, since if there exists a prime $p' \mid \prod_jp_j n_1n_2$ then $(n_1,n_2) \in G(\prod_j p_j)$ implies that $p'^2\mid \prod_jp_jn_1n_2$. In that case, either $p' = p_j$ for some $j$, or $p' \nmid \prod_j p_j$.  However, since $n_1,n_2$ are squarefree, if the latter is true  $p'$ divides both of them.\par
    The way we bound \eqref{goodtuples_coprimality_error} motivates our construction of the sieve weights we employ and is one of the main novelties of this paper. One might expect that appropriately chosen sieve weights of a standard upper bound sieve (e.g. just the Selberg sieve) have enough control over the contributions to \eqref{goodtuples_coprimality_error} coming from $r$  which have a prime factor smaller than  the sifting level $z$. If this works,  we can deal with contributions of the remaining $z$-rough $r$, because there will not be too many $n_1 \leq x$ with which $r$ can share a prime factor of this size. The difficulty in exploiting this comes from the fact that a Selberg sieve of sifting level $z$ and sieve weights level $D = z^2$ (which we require to be a small power of $R$) \textit{fails} to get rid of all numbers $r$ with $p(r)<z$ perfectly. We need to find a way to deal with those exceptions. \par
    Actually, it turns out that we do not really care about $r$ being exactly $z$-rough and for our purposes it will be enough if we can guarantee that $r$ are $w$-rough for some big enough $w$, which we are able to take \textit{a lot} smaller than $z$. For that reason, we choose our sieve to be a composition of the beta sieve of sifting level $w$ and level $D_1$ and the Selberg sieve of sifting level $z$ and level $D_2=z^2$. Then, if we take $D_1 \approx z^2$ for $w$ a lot smaller than this, Sieve Theory Fact \ref{fundamental_lemma} tells us that the combinatorial component of $\Lambda$ gives us good enough control of the sum over $r$ with $p(r) \leq w$ and in this case we will not be using the (lack of) coprimality at all. On the other hand, the combinatorial sieve has no effect on the $w$-rough $r$, as the beta sieve weights $\lambda_e'$ are supported on the divisors of $\prod_{p< w}p$.  In that case,  we use the bounds we have on the size of sieve weights and we show that there cannot be too many $r$ with all prime factors bigger than $w$ that share one of them with $\square \nmid n \leq x$. In this case the gcd condition is crucial, and the sieve weights play a background role.\par
    We proceed with the proof and deal with $r$ which are $w$-rough first
    \begin{equation}\label{w_rough_r}
        |a_{\prod_jp_j}| \frac{\log R}{R}    \sum_{\square \nmid n_1 \leq x} \sum_{\substack{R \leq r \leq 2R\\  r  \text{ odd and } w \text{-rough}}}\I\{(\prod_j p_jn_1,r)\neq 1)\}(\sum_{e \mid r}\lambda_e).
    \end{equation}For simplicity, we discard the leading factors for now. Using the definition of $\Lambda = (\lambda_e)_{e <D}$, the sum over $n_1 \text{ and }r$ is equal to
    \begin{align*}
    &\sum_{\square \nmid n_1 \leq x}\sum_{\substack{R \leq r \leq 2R \\ r \text{ odd and }w\text{-rough}}}\I\{(n_1\prod_j p_j,r)\neq 1)\}(\sum_{e \mid r}\lambda_e')(\sum_{e \mid r}\lambda_e'') \\
        & \leq\sum_{\substack{n_1 \leq x \\ \square \nmid n_1}} \sum_{\substack{R \leq r \leq 2R \\ w\text{-rough}} }(\sum_{e \mid r}\lambda_e'')\I\{(n_1\prod_j p_j,r)\neq 1)\},
    \end{align*}where the last line is true since $\lambda_e' $ are supported on divisors of $\prod_{p<w}p$. Again using the fact that $\lambda_e'' \leq d_3(e)$ (see \cite[Chapter~7]{Friedlander_Iwaniec}), where $d_3(n) = 1 \ast 1 \ast 1(n)$,  we bound the Selberg sieve weights by $1 \ast d_3(r) = d_4(r).$ Therefore the above is bounded by
    \begin{align*}
        &\sum_{\substack{n_1 \leq x \\ \square \nmid n_1}} \sum_{\substack{R \leq r \leq 2R \\ w\text{-rough}} }d_4(r)\I\{(n_1\prod_j p_j,r)\neq 1)\}\leq  \sum_{\substack{n_1 \leq x\\ \square \nmid n_1}}\sum_{\substack{q \mid n_1\prod_jp_j \\ q >w, q \in \PP}} \sum_{\substack{R \leq r \leq 2R\\ q \mid r}} d_4(r)\\
        &\ll \sum_{n \leq x}(\omega(n)+P)\frac{R}{w}(\log R)^{3} \ll \frac{Px(\log \log x)R (\log R)^{3}}{w}, 
    \end{align*}where in the second to last inequality the term $P$ arises from $q$ dividing  $\prod_j p_j$ and we used a classical estimate for sums of divisor function. As in \eqref{not_product_good_total}, we sum over the monomials of the original polynomial, using the bound on the coefficients $|a_{\prod_jp_j}|$ from \eqref{bound_on_coefficients}, so that the total error term corresponding to \eqref{w_rough_r} is
    \begin{equation}\label{error_rough}
    \ll \big(\frac{2\pi PN}{\delta} \big)^{2SY+1}\frac{x(\log R)^{3}(\log \log x)}{w}.
    \end{equation}This finishes dealing with the $w$-rough part of \eqref{goodtuples_coprimality_error}. \par 
    Assume now that $r$ has a prime factor smaller than $w$. We need to estimate 
    \begin{equation*}
        |a_{\prod_jp_j}| \frac{\log R}{R}    \sum_{\square \nmid n_1 \leq x} \sum_{\substack{R \leq r \leq 2R\\  r  \text{ odd and } p(r) \leq w}}\I\{(\prod_j p_jn_1,r)\neq 1)\}(\sum_{e \mid r}\lambda_e).
    \end{equation*}Ignoring the coprimality condition as promised before,  by the same bound as in the proof of \eqref{sieve_bound_2} we have
    \begin{align*}
        &\sum_{\substack{R \leq r \leq 2R\\  r  \text{ odd and } p(r) \leq w}}(\sum_{e \mid r}\lambda_e)\ll \lp(\frac{R}{\log w}e^{-\frac{\log D_1}{\log w}}\rp)^{1/2}\lp(\sum_{\substack{R \leq r \leq 2R\\  r  \text{ odd and } p(r) \leq w}}(\sum_{e \mid r}\lambda_e')(\sum_{e \mid r}\lambda_e'')^2\rp)^{1/2}\\
        &\ll R (\log R)^{63/2}\exp\bigg\{-\frac{\log D_1}{2\log w}\bigg\},
    \end{align*}so that 
    \begin{equation*}
        \frac{\log R}{R}\sum_{\substack{R \leq r \leq 2R\\  r  \text{ odd and } p(r) \leq w}}(\sum_{e \mid r}\lambda_e')(\sum_{e \mid r}\lambda_e'') \ll (\log R)^{33}\exp\lp\{- \frac{\log D_1}{2\log w}\rp\}.
    \end{equation*}This, summing over the $n_1$ and monomials $\prod_jp_j$, and using the bounds on coefficients $|a_{\prod_jp_j}|$ from \eqref{bound_on_coefficients} tells us that the contribution of $r$ with $p(r) \leq w$ to \eqref{goodtuples_coprimality_error} is
    \begin{equation}\label{error_smallprimedivisor}
        \ll (\frac{2\pi PN}{\delta} \big)^{2SY}\frac{x (\log R)^{33}}{\exp\lp\{\frac{\log D_1}{2\log w}\rp\}}. 
    \end{equation}\par
    Finally, we consider the polynomial expansion for genuine expectation with Rademacher RMFs instead of Legendre symbols. Estimating the expectation of the terms concerning $\prod_{j=1}^Y\tilde{g}_j$ on the random side is much easier, since we have
    \begin{align*}
        \E \prod_{j}f(p_j)\sum_{\substack{n_1, n_2 \leq x \\ \square \nmid n_1, n_2}}f(n_1)f(n_2)&= \sum_{\substack{n_1,n_2 \leq x\\ \square \nmid n_1,n_2}}\E f(n_1)f(n_2)f(\prod_jp_j).
    \end{align*}Using orthogonality of Rademacher RMFs on squarefree numbers, the expectations above are only equal to $1$ when $(n_1,n_2)$ are $\prod_j p_j$-good. Otherwise, the expectation is zero, so for any monomial $\prod_j f(p_j)$ we have
    \begin{equation*}
        a_{\prod_jp_j} \E\prod_j f(p_j)\lp|\sum_{\substack{n \leq x \\ \square \nmid n}}c(n)f(n)\rp|^2 =  a_{\prod_jp_j} \times \sum_{(n_1,n_2)\in G(\prod_j p_j)}c(n_1)\overline{c(n_2)},
    \end{equation*}which, up to a constant factor that depends only on the sieve, is the same as \eqref{deterministic_split}. Therefore, by collecting all the error terms from \eqref{error_notproductgood}, \eqref{error_rough} and \eqref{error_smallprimedivisor} which come from expanding $\prod_{i=1}^Y \tilde{g}_{j(i)}$ on the deterministic side, we have  
    \begin{align}\label{connecting_deterministic_to_random}
        & \frac{\log R}{R} \sum_{\substack{R \leq r \leq 2R\\ r \text{ odd }}}\Biggl(\sum_{e \mid r}\lambda_e\Biggr)\prod_{i=1}^Y\tilde{g}_{j(i)}\bigg(\Re(\sum_{p \leq P}\frac{a_i(p)(\tfrac{p}{r})}{\sqrt{p}}+\frac{a_i(p^2)(\tfrac{p}{r})^2}{p}\bigg)\Biggl|\sum_{\substack{n \leq x \\ \square \nmid n}}c(n)(\tfrac{n}{r})\Biggr|^2\\
        &= \bigg(\frac{\log R}{R}\sum_{\substack{R \leq r \leq 2R\\ r \text{ odd}}}(\sum_{e \mid r}\lambda_e)\bigg)\E \prod_{i=1}^Y\tilde{g}_{j(i)}\lp(\Re(\sum_{p \leq P}\frac{a_i(p)f(p)}{\sqrt{p}}+\frac{a_i(p^2)}{p})\rp)|\sum_{\substack{n \leq x \\ \square \nmid n}}f(n)|^2 \nonumber\\
        &+ O\lp(\bigg(\frac{2\pi PN}{\delta} \bigg)^{2SY}\lp(\frac{x^3}{R^{0.99}} + \frac{Px(\log\log x)(\log R)^{3}}{w} + \frac{x(\log R)^{33}}{\exp\{\frac{\log D_1}{2\log w}\}}\rp)\rp).\nonumber
    \end{align}Recall that we have also chosen $w= \exp\{(\log R)^{8/17}\}, D_1 = R^{0.0049}$, so that  
        \begin{align*}
            &\bigg(\frac{2\pi PN}{\delta} \bigg)^{2SY}\lp(\frac{Px^3}{R^{0.99}} + \frac{Px(\log\log x)(\log R)^{3}}{w} + \frac{x(\log R)^{33}}{\exp\{\frac{\log D_1}{2\log w}\}}\rp)\\
            &=\bigg(\frac{2\pi PN}{\delta} \bigg)^{2SY}\bigg(\frac{Px^3}{R^{0.99}} + \frac{Px(\log \log x) (\log R)^{3}}{\exp\{(\log R)^{8/17}\}}+ \frac{x(\log R)^{33}}{\exp\{0.00245(\log R)^{9/17}\}}\bigg).
        \end{align*}For $x \ll R^{0.49}$ this error is dominated by the second term, which is
        \begin{equation}\label{taylor_polynomial_error}
            \ll\bigg(\frac{2\pi PN}{\delta} \bigg)^{2SY} \frac{Px}{\exp\{\frac{(\log R)^{8/17}}{2}\}}.
        \end{equation}Finally, recall that we already showed in \eqref{sieve_bound_1} that the sieve weights provide a correct normalisation, so that
    \begin{align*}
        &\frac{\log R}{R}\sum_{\substack{R \leq r \leq 2R\\r \text{ odd}}}(\sum_{e \mid r}\lambda_e)\ll 1.
    \end{align*}This concludes dealing with the Taylor polynomial part of $\prod_{i=1}^Yg_i$. \par
Next, we deal with the remainder terms coming from the Taylor expansions of all the $g_{j(i)}$. Grouping up according to the smallest index $i$ at which we get a remainder, we bound the contributions coming from all the remainders by 
    \begin{align*}
     &\ll \frac{\log R}{R}\sum_{\substack{R\leq r \leq 2R\\ r \text{ odd}}}(\sum_{e \mid r}\lambda_e)\bigg(\sum_{i=1}^Y\frac{N|2\pi/\delta|^{2S}}{\delta S(2S)!}|\sum_{p \leq P}\frac{a_i(p)(\tfrac{p}{r})}{\sqrt{p}}+\frac{a_i(p^2)}{p}|^{2S}\\
     &\times \prod_{l=1}^{i-1}\bigg(1+O(\frac{N|2\pi/\delta|^{2S}}{\delta S(2S!)}|\sum_{p \leq P}\frac{a_l(p)(\tfrac{p}{r})}{\sqrt{p}}+\frac{a_l(p^2)}{p}|^{2S})\bigg)\bigg|\sum_{\substack{n \leq x \\ \square \nmid n}}c(n)(\tfrac{n}{r})\bigg|^2\bigg)
    \end{align*}Expanding the product, by H\"older's inequality and Lemma \ref{even_moment_estimate} (assuming that $xP^{2SY}<R^{99/200}$) and using $|a_i|\leq 1$, this is bounded by
    \begin{align*}
        &\ll \lp(\sum_{\square \nmid n \leq x}|c(n)|^2 d_3(n)\rp) \times \sum_{i=1}^Y \frac{N|2\pi/\delta|^{2S}}{\delta S(2S)!}\lp((iS)^{S} \bigg(16\sum_{p \leq P}\frac{1}{p}\bigg)^S+(2.2\log \log P)^{2S}\rp)\\
        &\times \prod_{l=1}^{i-1}    \bigg(1+O\bigg(\frac{N|2\pi/\delta|^{2S}}{\delta S(2S)!}\lp((iS)^{S} \bigg(16\sum_{p \leq P}\frac{1}{p}\bigg)^S+(2.2\log \log P)^{2S}\rp)\bigg)\bigg).
        \end{align*}By Mertens' second theorem we have 
        \begin{equation*}
            16\sum_{p \leq P}\frac{1}{p} \leq 16\log \log P + O(1).
        \end{equation*}Therefore, using  $|c(n)|\leq 1$ and $(2S)! \geq (2S/e)^{2S}$, we bound the above by
        \begin{align*}
            &\lp(\sum_{\square \nmid n \leq x}|c(n)|^2 d_3(n)\rp) \times \sum_{i=1}^Y \frac{N|2\pi/\delta|^{2S}}{\delta S(2S)!}\lp((iS)^{S} (16\log \log P+O(1))^S+(2.2\log \log P)^{2S}\rp)\\
            &\times \prod_{l=1}^{i-1}   \bigg(1+O\bigg(\frac{N|2\pi/\delta|^{2S}}{\delta S(2S)!}\lp((iS)^{S} (16\log \log P+O(1))^S+(2.2\log \log P)^{2S}\rp)\bigg)\bigg)\\
        &\ll x (\log x)^2\times \sum_{i=1}^Y\frac{N}{S\delta}\bigg(\lp(\frac{(4e\pi/\delta)^2i(\log \log P+O(1))}{S}\rp)^S+\lp(\frac{(2.2 e\pi/\delta\log \log P)^2}{S^2}\rp)^S\bigg)\\
        &\times\bigg(1+O\bigg(\frac{N}{\delta S}\bigg(\lp(\frac{(4e\pi/\delta)^2i(\log \log P+O(1))}{S}\rp)^S+\lp(\frac{(2.2 e\pi/\delta\log \log P)^2}{S^2}\rp)^S\bigg)\bigg)\bigg)^{i-1}.
        \end{align*}Applying Lemma \ref{even_moment_estimate} in the same manner,  we have the same (actually, marginally better) estimates for remainders on the RMFs side. Finally, note that if we pick $S = 2400 Y \lfloor \frac{1}{\delta^2}\log (N \log P)\rfloor,$ then the condition $xP^{2SY}< R^{99/200}$ is satisfied by assumption. With this choice,  the error term coming from remainders is
        \begin{equation}\label{remainders_error}
            \ll x(\log x)^2 \sum_{i=1}^Y  \frac{N}{\delta S}(0.5)^S(1+O(\frac{N}{\delta S}(0.5)^S))^{i-1} \ll x(\log x)^2 N (0.5)^S \ll \frac{x}{(N \log P)^{Y(1/\delta^2)}}.
        \end{equation}Additionally, with our choice of $S$, the bound from \eqref{taylor_polynomial_error} turns into 
        \begin{equation}\label{taylor_polynomial_error_two}
            \ll \bigg(\frac{PN}{\delta} \bigg)^{10000 (Y/\delta)^2\log(N\log P)}\frac{x}{\exp\{\frac{(\log R)^{8/17}}{2}\}},
        \end{equation}where we absorbed the additional $P$ inside the first factor. Therefore, by \eqref{connecting_deterministic_to_random}, \eqref{taylor_polynomial_error_two} and \eqref{remainders_error} 

\begin{align*}
        &\E^r\prod_{i=1}^Y g_{j(i)}(\Re(\sum_{p \leq P}\frac{a_i(p)(\tfrac{p}{r})}{\sqrt{p}}+ \frac{a_i(p^2)}{p}))\bigg|\sum_{\substack{n \leq x\\ \square \nmid n}}c(n)(\tfrac{n}{r})\bigg|^{2}\\
        &\ll \frac{\log R}{R}\bigg(\sum_{\substack{R \leq r \leq 2R\\ r \text{ odd}}}(\sum_{e \mid r}\lambda_e)\bigg)\E \prod_{i=1}^Y g_{j(i)}(\Re(\sum_{p \leq P}\frac{a_i(p)f(p)}{\sqrt{p}}+ \frac{a_i(p^2)}{p}))\bigg|\sum_{\substack{n \leq x\\ \square \nmid n}}c(n)f(n)\bigg|^{2} \\
        &+ O\lp(\bigg(\frac{PN}{\delta} \bigg)^{10000 (Y/\delta)^2\log(N\log P)}\frac{x}{\exp\{\frac{(\log R)^{8/17}}{2}\}}+\frac{x}{(N \log P)^{Y(1/\delta^2)}}\rp)\\
        &\ll \E \prod_{i=1}^Y g_{j(i)}(\Re(\sum_{p \leq P}\frac{a_i(p)f(p)}{\sqrt{p}}+ \frac{a_i(p^2)}{p}))\bigg|\sum_{\substack{n \leq x\\ \square \nmid n}}c(n)f(n)\bigg|^{2} \\
        &+ \bigg(\frac{PN}{\delta} \bigg)^{10000 (Y/\delta)^2\log(N\log P)}\frac{x}{\exp\{\frac{(\log R)^{8/17}}{2}\}}+\frac{x}{(N \log P)^{Y(1/\delta^2)}},
    \end{align*}which completes the proof. 
\end{proof}

\begin{remark}
We pause to consider what would happen for the full Legendre symbol sums. Under our assumptions, the analysis of the remainder terms goes through without major changes since we believe the additional logarithmic factors coming from a version of Lemma \ref{even_moment_estimate} for the full model remain overpowered by $(0.5)^S$ for short $x$. However, the part of the above Proposition, where we estimate the error terms coming from $G(\prod_j p_j)$ gets a little trickier, because there are more tuples which are $\prod_j p_j$-good (for any $n_1$, there will be $\approx (x/\text{sf}(n_1\prod_jp_j))^{1/2}$ $n_2$'s such that $(n_1,n_2)\in G(\prod_jp_j)$. Hence we have
    \begin{equation*}
 G(\prod_jp_j) \ll x^{1/2}\sum_{n_1 \leq x} \frac{1}{\text{sf}(n_1\prod_{j}p_j)^{1/2}}.
    \end{equation*}Define $s: = \text{sf}(\prod_jp_j)$. We can rewrite the above sum as
    \begin{align*}
    &\hspace{15pt}    \sum_{n \leq x}\frac{1}{\text{sf}(ns)^{1/2}} \leq  \sum_{\square \nmid a \leq xs}\frac{1}{a^{1/2}}\#\{n\leq x, m^2 \leq xs/a: ns = am^2\} \ll\sum_{\square \nmid a \leq xs}\frac{1}{a^{1/2}}\sum_{\substack{m \leq \sqrt{xs/a}\\s/\gcd(s,a) \mid m }}1\\
    &\ll \sum_{\square \nmid a \leq xs}\frac{1}{a}\frac{\sqrt{x}\gcd(s,a)}{\sqrt{s}} = \frac{\sqrt{x}}{\sqrt{s}}\sum_{\square \nmid a\leq xs}\frac{1}{a}\sum_{\substack{d\mid a\\d\mid s}}\phi(d),
    \end{align*}where $\phi$ is the Euler totient function. Here we used the fact that since $s$ is squarefree, then $s/\gcd(s,a)$ is squarefree too. Therefore if  $s/\gcd(s,a)$ divides $m^2$ it divides $m$ as well. Changing the order of summation we can bound the above by
    \begin{equation*}
        \ll \frac{\sqrt{x}}{\sqrt{s}}\sum_{d \mid s}\frac{\phi(d)}{d}\sum_{a \leq xs/d}\frac{1}{a} \ll \frac{\sqrt{x}}{\sqrt{s}}\log (xs)\sum_{d\mid s}1 \ll \sqrt{x}\log(x), 
    \end{equation*}by the divisor bound. This implies 
    \begin{equation*}
        |G(\prod_jp_j)| \ll x  \log (x). 
    \end{equation*}Coupled with this, classical estimates like $\sum_{n \leq x}\omega(n)^2 \ll x(\log \log x)^2$ and an application of Cauchy--Schwarz inequality will allow us to preserve the bound in the proof above (as the factors of $\log P$ or $\log x$ in the bound above can be made negligible by a soft modification of the parameters of the sieve).
\end{remark}We shall also need a quick corollary of the Proposition \ref{deterministic_to_random}. 
\begin{proposition}\label{deterministic_to_random_2}Let the functions $g_j$, with associated parameters $N,\delta$ be as in Approximation Result \ref{approximation}. Suppose $P$ is large, $Y \in \N$ such that $P^{10000(Y/\delta)^2\log(N\log P)} <R^{99/200}$. Let $f(n)$ denote a Rademacher random multiplicative function. Then, for any indices $-N \leq j(1),...,j(Y) \leq N+1$ and for any sequence $$(a_1(p))_{p \in \PP},(a_1(p^2))_{p \in \PP},...(a_Y(p))_{p \in \PP},(a_Y(p^2))_{p \in \PP}$$ of complex numbers having absolute values $\leq 1,$ we have 
    \begin{align*}
        &\E^r\prod_{i=1}^Y g_{j(i)}\bigg(\Re\big(\sum_{p \leq P}\frac{a_i(p)(\tfrac{p}{r})}{\sqrt{p}}+ \frac{a_i(p^2)}{p}\big)\bigg)\\
        &\ll\E \prod_{i=1}^Y g_{j(i)}\bigg(\Re\big(\sum_{p \leq P}\frac{a_i(p)f(p)}{\sqrt{p}}+ \frac{a_i(p^2)}{p}\big)\bigg) +\\ 
        &+  \bigg(\frac{PN}{\delta} \bigg)^{10000 (Y/\delta)^2\log(N\log P)}\frac{1}{\exp\{\frac{(\log R)^{8/17}}{2}\}}+\frac{1}{(N \log P)^{Y(1/\delta^2)}}.
    \end{align*}
\end{proposition}
The remaining ingredients necessary for the proof of Theorem \ref{main_thm}  are going to be lifted with negligible changes from \cite{harper2023typicalsizecharacterzeta}. First we have the following version of Parseval's identity for Dirichlet series. 
\begin{fact2}\label{Parseval}
    Let $(a_n)_{n \in \N}$ be any sequence of complex numbers and let 
    \begin{equation*}
        D(s): = \sum_{n \geq 1}\frac{a_n}{n^s}
    \end{equation*}denote the corresponding Dirichlet series and $\sigma_c$ denote its abscissa of convergence. Then, for any $\sigma>\max\{0,\sigma_c\},$ we have 
    \begin{equation}
        \int_0^{\infty}\frac{|\sum_{n\leq x}a_n|^2}{x^{1+2\sigma}}dx = \frac{1}{2\pi}\int_{-\infty}^{\infty}\lp|\frac{D(\sigma+it)}{\sigma+it}\rp|^2dt.
    \end{equation}
\end{fact2}
\begin{proof}
    See \cite[Section~5.1]{Montgomery_Vaughan_2006}. 
\end{proof}
We also need a version of the key probabilistic input coming from the theory of critical Gaussian Multiplicative Chaos, which is the source of the delicate logarithmic saving in our result. It comes in the following form, which is a corollary of \cite[Multiplicative Chaos Result~3]{almost_sure_fluctuations}:
\begin{fact3}\label{Multiplicative_Chaos_Rademacher}
Let $f(n)$ be a Rademacher random multiplicative function and let 
\begin{equation*}
    F_P^{\text{rand}}(s): = \prod_{p \leq P}\big(1+\frac{f(p)}{p^s}\big),
\end{equation*}for $s \in \C$. Uniformly for all large $P$, all $2/3 \leq q \leq 1$, and all $|N| \leq (\log P)^{1000}$ we have
\begin{equation*}
    \E\bigg(\int_{N-1/2}^{N+1/2}|F_P^{\text{rand}}(1/2+it)|^2dt\bigg)^q\ll (\log \log (|N|+10))^q\bigg(\frac{\log P}{1+(1-q)\sqrt{\log \log P}}\bigg)^{q}.
\end{equation*}
\end{fact3}
\begin{proof}
    See the proof of \cite[Multiplicative Chaos Result~3]{almost_sure_fluctuations} or \cite[Section~4]{HARPER_2020}. 
\end{proof}When discussing the method, we mentioned that the prime number sums that fix our Euler product do not change in a meaningful way when the argument $t$ changes a little. In fact, the sums that we are working with are some realisations of the Dirichlet polynomials $Q(.)$ mentioned in Lemma \ref{even_moment_estimate}. It is easy to check that these usually stay constant if the change in $t$ is $\approx \frac{1}{\log P}$; one could also view it as an example of Fourier uncertainty principle. This justifies our claim that it is enough for the ``conditioning" that we want to impose to be restricted to a net of $t$ with this spacing. Therefore, we want to establish a discretised version of Probability Theory Result \ref{Multiplicative_Chaos_Rademacher}, that will make it easier to apply in that setting. To do that, we prove the following two facts, which will be also useful later, when passing from integral averages of our Euler products to discrete averages.
\begin{fact3}\label{variance_at_short_intervals}
    For any large $P,$ any $|N| \leq (\log P)^{1000}$ we have
    \begin{equation*}
        \E \sum_{|k| \leq\frac{(\log P)^{1.01}}{2}}\int_{-\frac{1}{2(\log P)^{1.01}}}^{\frac{1}{2(\log P)^{1.01}}}\bigg|F_P^{\text{rand}}(1/2+i \frac{k}{(\log P)^{1.01}}+iN+it) -F_P^{\text{rand}}(1/2+i \frac{k}{(\log P)^{1.01}}+iN)\bigg|^2dt \ll (\log P)^{0.99}.
    \end{equation*}
\end{fact3}
\begin{proof}
    This is the same as the proof in the corresponding \cite[Lemma~2]{harper2023typicalsizecharacterzeta}, except we are dealing with $f(n)$ Rademacher so we have to use 
    \begin{equation*}
        \sum_{\substack{1\leq n, \square\nmid n\\n \text{ is $P$-smooth}}}\frac{1}{n} = \prod_{p <P}(1+ \frac{1}{p})\ll \log P,
    \end{equation*}instead of the corresponding Steinhaus bound.
\end{proof}

\begin{fact3}\label{discrete_multiplicative_chaos}
    Uniformly for all large $P, 2/3 \leq q \leq 1, |N| \leq (\log P)^{1000}$ we have 
    \begin{equation*}
        \E\bigg(\frac{1}{(\log P)^{1.01}}\sum_{|k|\leq \frac{(\log P)^{1.01}}{2}}\bigg|F_P^{\text{rand}}(1/2+i\frac{k}{(\log P)^{1.01}}+iN)\bigg|^2\bigg)^q\ll (\log \log (|N|+10))^q\bigg(\frac{\log P}{1+(1-q)\sqrt{\log \log P}}\bigg)^q.
    \end{equation*}
\end{fact3}
\begin{proof}
    The proof follows in the same way as that of \cite[Multiplicative Chaos Result~2]{harper2023typicalsizecharacterzeta} using Probability Theory Result \ref{variance_at_short_intervals}. 
\end{proof}Finally, we recall the following fact, which follows from Harper \cite[Euler Product Result~2]{Harper2019_moments_2}, that provides upper bounds for the expectation of the Rademacher random Euler products.
\begin{fact3}\label{random_euler_product_rademacher_bounds}
    If $f$ is a Rademacher random multiplicative function, then for any real $\alpha\geq 0,$ any real $100(1+\alpha^2)\leq x\leq y,$ and any real $- 1/(\log y)\leq \sigma\leq  1/(\log y)$ and $t_1$ we have 
    \begin{align*}
        &\E\prod_{x < p\leq y}\big|1+\frac{f(p)}{p^{1/2+\sigma+it_1}}\big|^{2\alpha} \\
        &\ll e^{O(\max\{\alpha, \alpha^2\})}\min\bigg\{\frac{\log y}{\log x},1+ \frac{(2|t_1|)^{1/100}}{\log x}\bigg\}^{|\alpha^2-\alpha|}(1+\min\bigg\{\frac{\log y}{\log x}, \frac{|t_1|^{-1}}{\log x}\bigg\})^{\alpha^2-\alpha}\bigg(\frac{\log y}{\log x}\bigg)^{\alpha^2}
    \end{align*}
\end{fact3}
\begin{proof}
    See proof and statement of \cite[Euler Product Result~2]{Harper2019_moments_2} and apply it with $\beta =0, t_1=t_2$.
\end{proof}Essentially, we will use this result to say that the probability of the random Euler products taking extreme values is very small. This was the last tool we needed for the proof of Theorems \ref{main_thm}
and \ref{second_theorem}. 
\subsection{Ingredients for the proofs of Theorem \ref{lower_bound} and Corollary \ref{magnitude_for_long_sums}}
For the proofs of Theorem \ref{lower_bound} and Corollary \ref{magnitude_for_long_sums} we will only need two ingredients. The first one is a version of P\'olya's Fourier expansion with smooth cutoff. We also record the Fourier coefficient of the smooth weight function $\omega$ explicitly.  

\begin{lemma}{P\'olya's Fourier expansion with smooth cutoff}\label{polya_fourier_smoothed}\\
Let  $r$ be a prime, $0<c<1, x = \lfloor cr\rfloor$ and $0 < \delta $ be such that $c+\delta<1$. Let $L_r: = \lfloor \delta r\rfloor$ and define $\omega_{x,r}: \Z/r\Z \ra \C$ by 
    \begin{equation*}
       \omega_{x,r}(n) = \begin{cases} 1 + \frac{n-L_r}{L_r} \text{ for } 0 \leq n\leq L_r \text{ mod }r \\
        1 \text{ for } L_r \leq n \leq x \text{ mod }r\\
        1 - \frac{n-x}{L_r} \text{ for } x \leq n \leq x+L_r \text{ mod }r\\
        0 \text{ for } x+L_r < n \leq r-1 \text{ mod }r.    
       \end{cases}
\end{equation*}Then, we have 
\begin{equation*}
        \sum_{n \leq r}(\tfrac{n}{r})\omega_{x,r}(n) = \tau((\tfrac{.}{r}))\sum_{1 \leq |k| \leq K}(\tfrac{k}{r})\hat{\omega}_{x,r}(k) + O_{\delta}(\frac{r^{1/2}}{K}),
    \end{equation*}where 
    \begin{equation}\label{explicit_fourier_coefficient}
        \hat{\omega}_{x,r}(k) := \frac{1}{r}\sum_{n \leq r-1}\omega_{x,r}(n)e_r(-nk)= \frac{1}{rL_r(e_r(-k)-1)^2}\bigg[e_r(-k) (e_r(-xk)-1)(e_r(-L_rk)-1)\bigg]
    \end{equation}is the $k$th Fourier coefficient of $\omega_{x,r}$ and $\tau(\chi)$ is the Gauss sum associated to a character $\chi$ modulo $r$.  
\end{lemma}
\begin{proof}
    First let us calculate the $k$th Fourier coefficient of $\omega_{x,r}$. We have 
\begin{align*}
        \hat{\omega}_{x,r}(k) &= \frac{1}{r}\sum_{0< m \leq r-1}\omega_{x,r}(m)e_r(-mk) \\
         &=\frac{1}{r}\bigg[\sum_{0 \leq m <  x+L_r}e_r(-mk) + \frac{1}{L_r}\sum_{0\leq m <L_r}(m-L_r)e_r(-mk) - \frac{1}{L_r}\sum_{x\leq m < x+L_r}(m-x)e_r(-mk)\bigg]\\
         &= \frac{1}{r}\bigg[\frac{e_r(-(x+L_r)k)-1}{e_r(-k)-1} + \frac{e_r(-L_rk)}{L_r}\sum_{0 \leq m <L_r}(m-L_r)e_r(-(m-L_r)k) \\
         &- \frac{e_r(-xk)}{L_r}\sum_{x \leq m < x+L_r}(m-x)e_r(-(m-x)k)\bigg].
    \end{align*}To estimate the two latter sums note that we have a convenient identity
    \begin{align*}
        \sum_{a \leq m \leq  b}m e_r(-m k) &= -\frac{r}{2\pi i} \frac{d}{dk}\bigg\{\sum_{a \leq m \leq b}e_r(-mk)\bigg\} = -\frac{r}{2\pi i} \frac{d}{dk}\bigg\{\frac{e_r(-(b+1)k)-e_r(-ak)}{e_r(-k)-1}\bigg\} \\
        &=   \frac{((b+1)e_r(-(b+1)k)-ae_r(-ak))(e_r(-k)-1)  - e_r(-k)(e_r(-(b+1)k)- e_r(-ak))}{(e_r(-k)-1)^2}.
    \end{align*}Change of variables and this identity imply
    \begin{align*}
        \hat{\omega}_{x,r}(k) &= \frac{1}{rL_r}\bigg[L_r\frac{(e_r(-(x+L_r)k)-1)}{(e_r(-k)-1)}+e_r(-L_rk)\sum_{-L_r \leq m <0}me_r(-mk)\\
        &-e_r(-xk)\sum_{0 \leq m <L_r} m e_r(-mk)\bigg]\\
        &= \frac{1}{rL_r(e_r(-k)-1)^2}\bigg[L_r(e_r(-(x+L_r)k)-1)(e_r(-k)-1)\\
        &+ e_r(-L_rk)\big(L_re_r(L_rk)(e_r(-k)-1)- e_r(-k)(1-e_r(L_rk))\big)\\
        &-  e_r(-xk)\big(L_re_r(-L_rk)(e_r(-k)-1)- e_r(-k)(e_r(-L_rk)-1))\bigg]\\
        & = \frac{1}{rL_r(e_r(-k)-1)^2}\bigg[e_r(-k)(e_r(-(L_r+x)k)-e_r(-xk)-e(-L_rk)+1)\bigg]\\
         &= \frac{1}{rL_r(e_r(-k)-1)^2}\bigg[e_r(-k) (e_r(-xk)-1)(e_r(-L_rk)-1)\bigg].
    \end{align*}Recall the defintion of the Gauss sum is
    \begin{equation*}
        \tau(\chi) = \sum_{a =1}^r\chi(a)e_r(a)
    \end{equation*}for any character $\chi$ modulo $r$. Therefore, by Fourier inversion we have 
    \begin{equation}\label{polya_fourier_smoothed_complete}
        \sum_{n \leq r}(\tfrac{n}{r})\omega_{x,r}(n) = \sum_{n \leq r}(\tfrac{n}{r})\sum_{k \leq r}\hat{\omega}_{x,r}(k)e_r(kn) =  \tau(\chi)\sum_{0<k \leq r-1}(\tfrac{k}{r})\hat{\omega}_{x,r}(k),
    \end{equation}since 
    \begin{equation*}
        \sum_{n \leq r}\chi(n)e_r(nk) = \overline{\chi(k)}\tau(\chi)
    \end{equation*}for primitive character $\chi$ modulo $r$ and $(k,r) =1$. From \eqref{explicit_fourier_coefficient} we see that $\hat{\omega}_{r,x}(k) \ll \frac{1}{rL_r \sin^2(\pi k/r)} \ll \frac{1}{rL_r ||k/r||^2}$. This, coupled with  \eqref{polya_fourier_smoothed_complete} implies 
    \begin{equation*}
          \sum_{n \leq r}(\tfrac{n}{r})\omega_{x,r}(n) = \tau((\tfrac{.}{r}))\sum_{1 \leq |k| \leq K}(\tfrac{k}{r})\hat{\omega}_{x,r}(k) + O\bigg(\frac{|\tau((\tfrac{.}{r}))|}{rL_r}\sum_{K \leq k \leq r/2}\frac{r^2}{k^2}\bigg)= \tau((\tfrac{.}{r}))\sum_{1 \leq |k| \leq K}(\tfrac{k}{r})\hat{\omega}_{x,r}(k) + O(\frac{r^{3/2}}{L_rK}),
    \end{equation*}where in the last line we used a standard result $|\tau(\chi)| = \sqrt{r}$ for primitive character $\chi$ modulo $r$ (see \cite[Theorem~9.7]{Montgomery_Vaughan_2006}).  The Lemma follows after inserting the definition of $L_r$. 
\end{proof}
The last ingredient of the paper is simply a consequence of partial summation, but we record it for convenience, as it will be referred to multiple times in the proof of Theorem \ref{lower_bound} and Corollary \ref{magnitude_for_long_sums}. 

\begin{lemma}\label{partial_summation_bounded_on_smoothed_full_sum}
    Let $r$ be prime, $c, x, \delta, L_r, \omega_{x,r}$ be as in the statement of Lemma \ref{polya_fourier_smoothed}. Then, we have 
    \begin{equation}
        \sum_{n \leq r}(\tfrac{n}{r})\omega_{x,r}(n) \ll \max_{N}|\sum_{n \leq N}(\tfrac{n}{r})|.
    \end{equation}
\end{lemma}
\begin{proof}
    By the definition of $\omega_{x,r}$ we have
    \begin{equation*}
        \sum_{n \leq r}(\tfrac{n}{r})\omega_{x,r}(n)  = \sum_{n \leq x+L_r}(\tfrac{n}{r}) + \frac{1}{L_r}\sum_{0 \leq n \leq L_r}(\tfrac{n}{r})(n-L_r) - \frac{1}{L_r}\sum_{x \leq n \leq x+L_r}(\tfrac{n}{r})(n-x).
    \end{equation*}The first sum is trivially bounded by the right hand side of Lemma \ref{partial_summation_bounded_on_smoothed_full_sum}. For the other two sums note that by partial summation we have 
    \begin{equation*}
      \frac{1}{L_r}  \sum_{0\leq n \leq L_r}(\tfrac{n}{r})(n-L_r) \ll  \frac{1}{L_r}\int_{0}^{L_r}|\sum_{n \leq t}(\tfrac{n}{r})| dt \ll \max_{N}|\sum_{n \leq N}(\tfrac{n}{r})|
    \end{equation*}and 
\begin{equation*}
        \frac{1}{L_r}\sum_{x \leq n \leq x+L_r}(\tfrac{n}{r})(n-x) \ll \max_{N}|\sum_{n \leq N}(\tfrac{n}{r})| + \frac{1}{L_r}\int_{x}^{x+L_r}|\sum_{n\leq t}(\tfrac{n}{r})| dt\ll  \max_{N}|\sum_{n \leq N}(\tfrac{n}{r})| .
\end{equation*}This finishes the proof of the Lemma. 
\end{proof}
\section{Proof of Theorems \ref{main_thm} and \ref{second_theorem}}
Given the work done in the previous section, the proofs of Theorems \ref{main_thm} and \ref{second_theorem} are generally the same as those of \eqref{typical_size_harper} and \eqref{typical_size_twisted_harper}, so in this section we restrict ourselves to a sketch. As described in the introduction we perform a deterministic version of the argument of \cite{HARPER_2020} until we can use Proposition \ref{deterministic_to_random} to pass to random averages. Assume that $x$ is large, for otherwise the theorems are trivial. We first notice that we can reduce proving our theorem to the case when $2/3 \leq q \leq 1,$ since for smaller $q$ Hölder's inequality implies
\begin{equation*}
    \E^r\bigg|\sum_{\substack{n \leq x\\ \square \nmid n}}(\tfrac{n}{r})\bigg|^{2q}\leq \bigg(\E^r\bigg|\sum_{\substack{n \leq x\\ \square \nmid n}}(\tfrac{n}{r})\bigg|^{4/3}\bigg)^{3q/2}.
\end{equation*}This gives Theorem \ref{main_thm}, assuming we prove it for $2/3 \leq q \leq 1$. Therefore, from now on we assume $q$ is in that range. By H\"older's inequality
\begin{align*}
 &\hspace{15pt}   \E^r\bigg|\sum_{\substack{n \leq x, P(n) \leq x^{1/\log \log x}\\ \square \nmid n}}(\tfrac{n}{r})\bigg|^{2q} \leq \bigg(\E^r\bigg|\sum_{\substack{n \leq x, P(n) \leq x^{1/\log \log x}\\ \square \nmid n}}(\tfrac{n}{r})\bigg|^{2}\bigg)^q \\
 &\ll \bigg(\frac{\log R}{R}\sum_{\substack{R \leq r \leq 2R\\ r \text{ odd}}}(\sum_{e\mid r}\lambda_e)\bigg|\sum_{\substack{n \leq x,P(n)\leq x^{1/\log \log x}\\\square \nmid n}}(\tfrac{n}{r})\bigg|^2\bigg)^q.
\end{align*}By Number Theory Factt \ref{nt_fact} with $a_n$ equal to the indicator function of $n$ being $x^{1/\log \log x}$-smooth and squarefree this is 
\begin{equation*}
    \ll \bigg(\E \bigg|\sum_{\substack{n \leq x,P(n)\leq x^{1/\log \log x}\\\square \nmid n}}f(n)\bigg|^2 + \frac{x^3}{R^{0.99}}\bigg)^q \ll \bigg(\Psi(x,x^{1\log\log x})+\frac{x}{R^{0.01}}\bigg)^q
\end{equation*}by orthogonality of Rademacher RMFs on squarefree numbers and the fact that $x \ll R^{0.49}$. Then, classical estimates on smooth numbers, like \cite[Theorem~7.6]{Montgomery_Vaughan_2006} tell us that the above is of negligible order compared to the upper bound in Theorem \ref{main_thm} and we see that to prove our theorems it is enough to deal with $n$ that have $P(n)> x^{1/\log \log x}$. As mentioned in the introduction, we want to choose the parameter $P$ to be comparable to $x$ on a doubly logarithmic scale. We make this choice now and choose $P \approx \exp\{(\log x)^{1/17}\},$ where the specific choice of the exponent of the logarithm is chosen to ensure good interaction of the various error terms, but anything smaller than $1/17$ will do. For the same technical reasons as \cite{harper2023typicalsizecharacterzeta} we define $P$ to be the largest number smaller than that, such that $(\log P)^{0.01}$ is an integer. Then, we have $\log P \asymp (\log x)^{1/17}$ and $\log \log P \asymp \log \log x$ so to prove Theorem \ref{main_thm} it is enough for us to show
\begin{equation}\label{new_main}
    \E^r|\sum_{\substack{n \leq x, P(n)>x^{1/(\log \log x)}\\ \square\nmid n}}(\tfrac{n}{r})|^{2q}\ll \bigg(\frac{x}{1+(1-q)\sqrt{\log \log P}}\bigg)^{q}.
\end{equation}\par
We proceed as advertised and impose a \say{conditional expectation} on the deterministic side that is supposed to localise the exponential sums on a net of all $t$ that we are considering. It turns out that the values of $t$ we need to condition on go somewhere up to $(\log P)^{0.01}$ and we choose the spacing between them to be roughly $1/(\log P)^{1.01}$. Define $M:= 2 (\log P)^{1.02}$ where  $M \in \N$ by our choice of $P$. For each $|k|\leq M,$ each $r \in [R,2R]$ we define $$S_k(r) := \Re\bigg(\sum_{p \leq P} \bigg(\frac{(\tfrac{p}{r})}{p^{1/2+ik/(\log P)^{1.01}}}-\frac{1}{2p^{1+2ik/(\log P)^{1.01}}}\bigg)\bigg).$$These are the exponential sums which determine the size of the Euler product at time $t \approx k/(\log P)^{1.01}.$ Finally, recall from Approximation Result \ref{approximation} that we have a collection of functions $g_j$, which partition unity and approximately localise its argument based on two parameters $N,\delta$ .  We can set these parameters as we please at this point. Later, it will turn out that, as in \cite{harper2023typicalsizecharacterzeta}, we will need to choose the precision parameter $\delta$ to be a negative power of $\log P$ and the range parameter $N$ can be chosen to be a suitable multiple of $\log \log P$. Regardless of this choice, we always have
\begin{equation*}
    \prod_{i=-M}^{M}(\sum_{-N \leq j \leq N+1}g_j(S_i(r))) \equiv 1,
\end{equation*}so we can attach this product inside the averaging on the left hand side of \eqref{new_main} without any change. The goal of this is that we are now able to approximately localise $S_k(r)$ for any $r$ for all $|k| \leq M$. We define $$\sigma_{\vj} := \E^r \prod_{i=-M}^M g_{j(i)}(S_i(r)) \text{ and } \E^{\vj}W(r) : =\sigma_{\vj}^{-1}\E^r W(r) \prod_{i=-M}^Mg_{j(i)}(S_i(r)),$$for any $W(r)$ and $\vj(i) \in [-N,N+1]$. The $\E^{\vj}$ corresponds to the conditional expectation that we wanted to construct and $\sigma_{\vj}$ to the associated probabilities of the events we are conditioning on. Note that $\E^{\vj} 1 =1,$ so it is okay to use H\"older's inequality for this ``conditional measure". With this notation, we proceed by switching the order of summation and taking product in the averaging, which allows us to construct a ``tower law"-like averaging using $\sigma_{\vj}$ and $\E^{\vj}$ instead of their random counterparts. This gives us
\begin{align*}
       &\hspace{15pt}\E^r\bigg|\sum_{\substack{n \leq x, P(n)>x^{1/(\log \log x)}\\ \square\nmid n}}(\tfrac{n}{r})\bigg|^{2q}\leq\sum_{-N\leq j(-M),...,j(0),...,j(M)\leq N+1}\sigma_{\vj}\E^{\vj}\bigg|\sum_{\substack{n \leq x, P(n)>x^{1/(\log \log x)}\\ \square\nmid n}}(\tfrac{n}{r})\bigg|^{2q}\\
       &\leq \sum_{-N\leq j(-M),...,j(0),...,j(M)\leq N+1}\sigma_{\vj}\big(\E^{\vj}\bigg|\sum_{\substack{n \leq x, P(n)>x^{1/(\log \log x)}\\ \square\nmid n}}(\tfrac{n}{r})\bigg|^2\big)^q\\
\end{align*}by H\"older's inequality for $\E^{\vj}$.  At this point we are dealing with conditioned second moments, so we are ready to use Proposition \ref{deterministic_to_random} to pass to the random side. Define 

\begin{align*}
&S_k(f) := \Re\bigg(\sum_{p \leq P} \bigg(\frac{f(p)}{p^{1/2+ik/(\log P)^{1.01}}}-\frac{1}{2p^{1+2ik/(\log P)^{1.01}}}\bigg)\bigg),\\
  & \sigma_{\vj}^{\text{rand}}  := \E \prod_{i=-M}^Mg_{j(i)}(S_i(f)) \text{ and } \E^{\vj,\text{rand}} W : = \frac{1}{\sigma_{\vj}^{\text{rand}}}\E W \prod_{i=-M}^Mg_{j(i)}(S_i(f)) .
\end{align*}
When we use  Proposition \ref{deterministic_to_random} with $Y= 2M+1,$ we assume that our final choices of $N,\delta$ satisfy the condition $xP^{10000((2M+1)/\delta)^2\log(N\log P)}< R^{99/200}, x \ll R^{0.49}$. The argument gives us, for each $\vj$
\begin{align*}
    &\E^{\vj}\bigg|\sum_{\substack{n \leq x, P(n) >x^{1/\log \log x}\\ \square \nmid n}}(\tfrac{n}{r})\bigg|^{2} \ll \frac{1}{\sigma_{\vj}}\bigg(\E \prod_{i=-M}^Mg_{j(i)}(S_i(f))\bigg |\sum_{n \leq x, P(n) > x^{1/\log \log x}}f(n)\bigg|^2\\
    &+  \bigg(\frac{PN}{\delta} \bigg)^{10000 ((2M+1)/\delta)^2\log(N\log P)}\frac{x}{\exp\{\frac{(\log R)^{8/17}}{2}\}}+\frac{x}{(N \log P)^{(2M+1)(1/\delta^2)}}\bigg)\\
    &\ll \frac{1}{\sigma_{\vj}}\bigg(\E \prod_{i=-M}^Mg_{j(i)}(S_i(f))\bigg |\sum_{n \leq x, P(n) > x^{1/\log \log x}}f(n)\bigg|^2+O\lp(\frac{x}{(N \log P)^{(2M+1)(1/\delta^2)}}\rp)\bigg),
\end{align*}if we assume our future choices of $\delta, N$ are such that 
\begin{equation*}
     \bigg(\frac{PN}{\delta} \bigg)^{10000 ((2M+1)/\delta)^2\log(N\log P)}\frac{x}{\exp\{\frac{(\log R)^{8/17}}{2}\}}\ll \frac{x}{(N \log P)^{(2M+1)(1/\delta^2)}}.
\end{equation*}This is now the same error term as in \cite{harper2023typicalsizecharacterzeta}. We pass from $\sigma_{\vj}$ to the random counterpart $\sigma_{\vj}^{\text{rand}}$ similarly, using Proposition \ref{deterministic_to_random_2}. Hence, following the argument of \cite{harper2023typicalsizecharacterzeta}, the proof of Theorem \ref{main_thm} now boils down to showing
\begin{equation*}
    \sum_{\vj \in [-N,N+1]^{2M+1}}\sigma_{\vj}^{\text{rand}} \bigg(\E ^{\vj, \text{rand}}\bigg|\sum_{\substack{n \leq x \\ P(n) >x^{1/\log \log x}}}f(n)\bigg|^{2}\bigg)^q \ll \bigg(\frac{x}{1+(1-q)\sqrt{\log \log P}}\bigg)^q.
\end{equation*}Note that at this point we successfully passed from averages of deterministic functions to expectations of genuinely random things. Now, since Rademacher $f(n)$ are orthogonal on squarefree numbers, we get rid of the randomness coming from primes $p >P$  and here it is crucial that each remaining $n$ has a prime divisor of this size, since $x^{1/\log\log x}>P.$ After expanding the square inside $\E^{\vj, \text{rand}}$ we get 
\begin{align*}
      &\hspace{15pt}\sum_{\vj \in [-N,N+1]^{2M+1}}\sigma_{\vj}^{\text{rand}} \bigg(\E ^{\vj, \text{rand}}\bigg|\sum_{\substack{n \leq x \\ P(n) >x^{1/\log \log x}}}f(n)\bigg|^{2}\bigg)^q \\
      &=   \sum_{\vj \in [-N,N+1]^{2M+1}}\sigma_{\vj}^{\text{rand}} \bigg(\E ^{\vj, \text{rand}}\sum_{\substack{\square \nmid m\leq x \\ P(m)>x^{1/\log \log x}\\ P\text{-rough} }}\bigg|\sum_{\substack{n \leq x/m \\P\text{-smooth }}}f(n)\bigg|^{2}\bigg)^q.
\end{align*}
This secures two of the checkpoints of the method: passing to averages of random objects and getting rid of the randomness coming from big primes.\par
The next steps are passing to the Euler product and controlling the extreme values it takes. We smooth out the sum over the $P$-rough parts, pick up acceptable error terms and after a change of variable (everything as in \cite{harper2023typicalsizecharacterzeta}), our problem is reduced to bounding 
\begin{align*}
     &\hspace{15pt}\sum_{\vj}\sigma^{\text{rand}}_{\vj}\big(\frac{x}{\log P}\big)^{q}\bigg(\E^{\vj, \text{rand}} \int_1^{x^{1-1/\log \log x}} \bigg|\sum_{\substack{n \leq z \\n \text{ is $P$-smooth}}}f(n)\bigg|^2 \frac{dz}{z^2}\bigg)^q \\
     &\ll \big(\frac{x}{\log P}\big)^q\sum_{\vj}\sigma^{\text{rand}}_{\vj}\bigg(\E^{\vj, \text{rand}} \int_0^{\infty} \bigg|\sum_{\substack{n \leq z \\n \text{ is $P$-smooth}}}f(n)\bigg|^2 \frac{dz}{z^2}\bigg)^q.
\end{align*}We are in shape to apply Harmonic Analysis Result \ref{Parseval} to the inner integral. After doing that, it remains to show that 
\begin{equation*}
    \big(\frac{x}{\log P}\big)^{q}\sum_{\vj}\sigma^{\text{rand}}_{\vj}\bigg(\E^{\vj, \text{rand}} \int_{-\infty}^{\infty} \frac{|F_P^{\text{rand}}(1/2+it)|^2}{|1/2+it|^2}dt\bigg)^q \ll \bigg(\frac{x}{1+(1-q)\sqrt{\log \log P}}\bigg)^q
\end{equation*}Splitting the range of integration into unit intervals we bound the left hand side by
\begin{align}\label{parseval_to_euler_product}
     &\leq \big(\frac{x}{\log P}\big)^{q}\sum_{v=-\infty}^{\infty}\frac{1}{(|v|+1)^{4/3}}\sum_{\vj}\sigma^{\text{rand}}_{\vj}\bigg(\E^{\vj, \text{rand}} \int_{v-1/2}^{v+1/2} |F_P^{\text{rand}}(1/2+it)|^2dt\bigg)^q,
\end{align}Using that we restricted to $q \geq 2/3$, we can use H\"older's inequality on $\sum_{\vj}\sigma_{\vj}$, linearity of expectation and orthogonality of random multiplicatice functions to bound the contributions of all $|v|\geq (\log P)^{0.01}$ by
\begin{align*}
       &\hspace{15pt} \big(\frac{x}{\log P}\big)^{q}\sum_{|v| \geq (\log P)^{0.01}}\frac{1}{(|v|+1)^{4/3}}\big(\E \int_{v-1/2}^{v+1/2} |F_P^{\text{rand}}(1/2+it)|^2dt\bigg)^q\\
       &\ll \big(\frac{x}{\log P}\big)^q\sum_{|v|<(\log P)^{0.01}}\frac{1}{(|v|+1)^{4/3}}\big(\sum_{\substack{\square \nmid n\geq 1\\P\text{-smooth}}}^{\infty}\frac{1}{n}\big)^q \ll \frac{x^q}{(\log P)^{1/300}},
\end{align*}which is negligible. Therefore, to finalize the proof of the bound in \eqref{new_main}, it is enough to check that uniformly for all $|v| < (\log P)^{0.01}$ we have 
\begin{equation}\label{newer_main_thm}
    \sum_{\vj}\sigma^{\text{rand}}_{\vj}\bigg(\E^{\vj, \text{rand}} \int_{v-1/2}^{v+1/2} |F_P^{\text{rand}}(1/2+it)|^2dt\bigg)^q \ll (\log \log (|v| + 10))^q \bigg(\frac{\log P}{1+(1-q)\sqrt{\log \log P}}\bigg)^q.
 \end{equation}On summing over $v$, this would give us the desired result, as the factors of $(\log \log |v|+10)$ are completely cancelled by the spare powers of $(|v|+1)^{-4/3}$ upon summation. We will only summarise the details for the case $v=0,$ as there is little notable difference for other $v$'s as the imaginary parts $t$ in the conditioning are covered up to $M/(\log P)^{1.01} = 2 (\log P)^{0.01}$.
 
Because the conditioning is discrete, we use Probability Theory Result \ref{variance_at_short_intervals} to move from an integral average to a discretized one. Afterwards, we wish to get rid of the (random) set of the badly behaved points, at which the Euler product takes extreme values. The differences in description of our \say{bad set}
\begin{equation}
    \TT :=\left\{k \in \Z: |F_P^{\text{rand}}(1/2+i \frac{k}{(\log P)^{1.01}})| \geq (\log P)^{1.51} \text{ or }|F_P^{\text{rand}}(1/2+i \frac{k}{(\log P)^{1.01}})| \leq \frac{1}{(\log P)^{1.1}}\right\},
\end{equation}and that of \cite{harper2023typicalsizecharacterzeta} correspond to the differences in the behaviour of the Euler products of Rademacher and Steinhaus RMFs. We have
\begin{equation*}
    \E \I\{k \in \TT\}|F_{P}^{\text{rand}}(1/2+i\frac{k}{(\log P)^{1.01}})|^2\ll\frac{1}{((\log P)^{1.51})^{0.002}}\E|F_{P}^{\text{rand}}(1/2+i\frac{k}{(\log P)^{1.01}})|^{2.002}+\frac{1}{(\log P)^{2.2}}.
\end{equation*}By Probability Theory Result \ref{random_euler_product_rademacher_bounds} we can bound the expectation of the random Euler product, so that the above is
\begin{align*}
    \ll (\log P)^{1.003002-0.00302} = (\log P)^{0.999982},
\end{align*}and continuing exactly as in \cite{harper2023typicalsizecharacterzeta} the total contributions of $k \in \TT$ to \eqref{newer_main_thm} can be bounded by $(\log P)^{0.999982q},$ which is negligible. Finally, we choose the parameter $N$, so that for $k \notin \TT$  the prime number sums corresponding to the logarithms of the Euler product will be smaller than $N$. Since $k \notin \TT$ we have that 
\begin{equation*}
    |S_k(f)| = |\log |F_P^{\text{rand}}(1/2+i\frac{k}{(\log P)^{1.01}})||+ O(1) \leq 1.51 \log \log P+O(1).
\end{equation*}
Assume we choose $N \geq 1.55 \log \log P$. The point of  doing all this is that we want to pass from our  ``approximate conditioning" to an exact one. This will allow us to get rid of the randomness inside $\E^{\vj,\text{rand}}$, so that the only remaining random averaging is on the outside of the $q$th power, at which point we get close to being able to invoke Probability Theory Result \ref{discrete_multiplicative_chaos}. To finalize the transition to the exact conditioning (for each $\vj$ we need to deal with contributions of these $S_k$, which are not close to $j(k)$) we need to pick a suitable parameter $\delta$.  In the same way as \cite{harper2023typicalsizecharacterzeta} we show that the terms with $|S_k(f)-j(k)|>1$ contribute at most 
\begin{equation*}
    \bigg(\frac{\delta}{(\log P)^{1.01}}\sum_{|k|\leq \frac{(\log P)^{1.01}}{2}}\sum_{-N \leq j(k) \leq N+1}\E |F_P^{\text{rand}}(1/2+i\frac{k}{(\log P)^{1.01}})|^2\bigg)^q \ll (\delta N\log P)^q,
\end{equation*}which is negligible in \eqref{newer_main_thm} as long as $\delta \leq (N\sqrt{\log \log P})^{-1}$. The punchline is that, as we wanted, the remaining sums are localised and no longer random, so we can get rid of $\E^{\vj,\text{rand}}$. The only randomness appears in the outer averaging over $\sigma_{\vj}$, so we are almost ready to use Probability Theory Result \ref{discrete_multiplicative_chaos}. Therefore, we perform the final steps of the proof inside  \cite{harper2023typicalsizecharacterzeta} to pass to the left hand side of Probability Theory Result \ref{discrete_multiplicative_chaos}, while picking up one last error term, which by H\"older can be bounded by
\begin{equation*}
    \bigg(\delta N (\log P)^{3.02}\bigg)^q.
\end{equation*}Once again  the difference in bounds from \cite{harper2023typicalsizecharacterzeta} comes from the choice of $\TT.$ This is negligible for \eqref{newer_main_thm}  if we can choose $\delta$ such that
\begin{equation*}
    \delta \leq \frac{1}{N(\log P)^{2.02}\sqrt{\log \log P}}.
\end{equation*}\par
Hence, we complete the proof of \eqref{newer_main_thm} and therefore also \eqref{new_main} and Theorem \ref{main_thm},  if we can choose the parameters $\delta$ and $N$ satisfying all assumptions made throughout this paper. We collect these assumptions below. 

\begin{align*}
      &\delta \leq \frac{1}{N(\log P)^{2.02}\sqrt{\log \log P}}, \hspace{15pt}\delta \leq \frac{1}{N\sqrt{\log \log P}},\hspace{15pt}N \geq 1.55\log \log P,
\end{align*}\\
\begin{equation*}
    \bigg(\frac{PN}{\delta} \bigg)^{10000 ((2M+1)/\delta)^2\log(N\log P)}\frac{x}{\exp\{\frac{(\log R)^{8/17}}{2}\}}\ll \frac{x}{(N \log P)^{(2M+1)(1/\delta^2)}}
\end{equation*}\\
\begin{equation*}
        xP^{10000 ((2M+1)/\delta)^2\log(N\log P)}< R^{99/200}.
    \end{equation*}\\
Recalling that we chose $P = \exp\{(\log x)^{1/17}\}, M:= 2 (\log P)^{1.02}$, we can see that these are all true with $N = 1.55 \log \log P, \delta = (\log P)^{-2.03}$.\par
The proof of Theorem \ref{second_theorem}  follows similarly to \cite[Theorem~3]{harper2023typicalsizecharacterzeta}, with obvious modifications of the Euler products (it is even easier in our case as there is no need to get rid of the few small primes). Proposition \ref{deterministic_to_random} is quite general, so we can use it to pass from the deterministic to random quantities again and the whole analysis stays the same as in the case $h(n)=1$, until \eqref{parseval_to_euler_product}. Then, instead of $F_P^{\text{rand}}(s)$ we need to work with
\begin{equation*}
     F_{P,h}^{\text{rand}}(s): =\prod_{ p \leq P}\bigg(1+ \frac{f(p)h(p)}{p^{s}}\bigg).
\end{equation*}
Using that $h(p) \in \{\pm 1\}$ we know that $(f(p))_{p \in \PP}$ follows the same distribution as $(f(p)h(p))_{p\in\PP}$, so that the right hand side of \eqref{new_main} remains unchanged.

\section{Proof of Theorem \ref{lower_bound} and Corollary \ref{magnitude_for_long_sums}}
The proof follows the outline from the introduction. As mentioned, the key ingredient is showing a lower bound for the second moment
\begin{equation}\label{second_moment_smoothed}
    \E^r\big|\sum_{n \leq r}(\tfrac{n}{r})\omega_{x_r,r}\big|^2 \gg_{\delta, c} R.
\end{equation}
With the notation of Theorem \ref{lower_bound}, for any prime $r \in [R,2R]$ we invoke Lemma \ref{polya_fourier_smoothed} with $x= x_r$ and $K= \log R.$ The error term from the smooth version of Polya's Fourier expansion is negligible for \eqref{second_moment_smoothed}, so it remains to show that 
\begin{equation*}
    \E^r |\tau((\tfrac{.}{r}))\sum_{1 \leq |k| \leq \log R}(\tfrac{k}{r})\hat{\omega}_{x_r,r}(k)|^{2} \gg_{\delta,c} R.
\end{equation*}This is the same as 
\begin{equation*}
    \E^{r}\big|\sum_{1 \leq |k|\leq \log R}(\tfrac{k}{r})\hat{\omega}_{x_r,r}(k)\big|^2 \gg_{\delta, c} 1,
\end{equation*}using a well known fact that $|\tau(\chi)| = \sqrt{r}$ for any primitive character modulo $r$ (see for example \cite[Theorem~9.7]{Montgomery_Vaughan_2006}), and the fact that $r \asymp R$. \par
To proceed, note that we can split the average over the primes into two averages: the first one over $r \equiv 1 \pmod  4$, for which $(\tfrac{-1}{r}) = 1$, and $r \equiv 3 \pmod 4$, for which $(\tfrac{-1}{r}) = -1$. By the prime number theorem in arithmetic progressions, there is roughly an equal amount of $r$ in each of these two residue classes. Therefore, we can lower bound $\E^r $ by, say, only the average over $r \in [R, 2R]$ such that $r \equiv 1 \pmod 4$
\begin{equation}\label{passing_to_even}
    \E^{r}\big|\sum_{1 \leq |k|\leq \log R}(\tfrac{k}{r})\hat{\omega}_{x_r,r}(k)\big|^2  \gg \frac{\log R}{R}\sum_{\substack{R \leq r \leq 2R \\ r \equiv 1  [4]}}\big|\sum_{1 \leq k \leq \log R}(\tfrac{k}{r})(\hat{\omega}_{x_r,r}(k) +\hat{\omega}_{x_r,r}(-k))\big|^2.
\end{equation}Plugging in the expression \eqref{explicit_fourier_coefficient} for $\hat{\omega}_{x_r,r}(k)$, using Euler's formula, we can rewrite the above sum over $r$ as 
\begin{align*}
    \hspace{15pt}&\sum_{\substack{R \leq r \leq 2R \\ r \equiv 1  [4]}}\bigg|\sum_{1 \leq k \leq \log R}(\tfrac{k}{r})\frac{-2\sin(\tfrac{\pi x_r k}{r})\sin(\tfrac{\pi L_r k}{r})}{rL_r\sin ^2(\tfrac{\pi k}{r})}\cos(\tfrac{-\pi(x_r+L_r)k}{r})\bigg|^2 \\
    &\asymp_{\delta} \sum_{\substack{R \leq r \leq 2R \\ r \equiv 1  [4]}}\bigg|\sum_{1 \leq k \leq \log R}(\tfrac{k}{r})\frac{-8\sin(\tfrac{\pi x_r k}{r})\sin(\tfrac{\pi L_r k}{r})}{ k^2}\cos(\tfrac{-\pi(x_r+L_r)k}{r})\bigg|^2.
\end{align*}In the last line, we used the Taylor expansion of the sine in the denominator. This can be simplified to get rid of the dependence on $r$ in the trigonometric functions. By the Mean Value Theorem, since $x_r = \lfloor r c\rfloor, L_r = \lfloor\delta r\rfloor$ and $\sin(\alpha), \cos(\alpha) \leq 1$ we have 
    \begin{align*}
        &\hspace{15pt} \big|\sin(\tfrac{\pi x_r k}{r})\sin(\tfrac{\pi L_r k}{r})\cos(\tfrac{\pi(x_r+L_r)k}{r}) - \sin(\pi ck)\sin(\pi \delta k)\cos(\pi(c+\delta)k)\big| \ll \frac{\log R}{r} \ll \frac{\log R}{R}.
    \end{align*}Therefore, we can rewrite the sum over $r$ as 
    \begin{align*}
        &\asymp \sum_{\substack{R \leq r \leq 2R \\ r \equiv 1 [4]}}\bigg|\sum_{1 \leq k \leq \log R}(\tfrac{k}{r})\frac{\sin(\pi c k) \sin(\pi \delta k)\cos(\pi (c+\delta)k)}{k^2}+O(\frac{\log R}{R})\bigg|^2\\
        &\asymp \sum_{\substack{R \leq r \leq 2R \\ r \equiv 1[4]}}\bigg|\sum_{1 \leq k \leq \log R}(\tfrac{k}{r})\frac{\sin(\pi c k)\sin(\pi \delta k)\cos(\pi (c+\delta)k)}{k^2}\bigg|^2+ O(\log R).
    \end{align*}The error term is negligible for \eqref{second_moment_smoothed}, so we focus on estimating the remaining sum over $r$. We expand the square and see that it is equal to
\begin{align}\label{preparing_for_siegel_walfisz}
   & \asymp \sum_{\substack{R \leq r \leq 2R \\ r \equiv 1  [4]}}\sum_{\substack{\square \nmid s \leq \log R}}\bigg|\sum_{\substack{1 \leq k \leq \log R\\ \text{sf}(k)=s}}\frac{\sin(\pi c k)\sin(\pi \delta k)\cos(\pi (c+\delta)k)}{ k^2}\bigg|^2\\
    &+\sum_{\substack{\square \nmid s_1, s_2 \leq \log R\\
        s_1\neq s_2}} \big(\sum_{\substack{k_1\leq \log R\\\text{sf}(k_1)=s_1}}1\big)\big(\sum_{\substack{k_2\leq \log R\\\text{sf}(k_2)=s_2}}1\big)\prod_{i=1}^2 \frac{\sin(\pi c k_i)\sin(\pi \delta k_i)\cos(\pi(c+\delta)k_i)}{k_i^2}\sum_{\substack{r \in \PP \\ R \leq r \leq 2R\\ r \equiv 1[4]}}(\tfrac{s_1s_2}{r}).
\end{align}In the second line there is a character sum over primes, which is exactly the one we wish to show has a lot of cancellation using the Siegel--Walfisz theorem. By the corollary to the Siegel-Walfisz Theorem \cite[Corollary~11.18]{Montgomery_Vaughan_2006} and since $s_i \leq \log R$, the sum over $r$ is bounded by 
\begin{equation*}
    \ll R \exp\{-C(\log R)^{1/2}\}\ll R\exp\{-(\log R)^{2/5}\},
\end{equation*}for some absolute constant $C$. By the triangle inequality, we can sum over $s_1,s_2,k_1,k_2$ and absorb the additional powers of the logarithm into the exponential. Combining this with \eqref{passing_to_even} gives
\begin{equation*}
    \E^r \big|\sum_{1 \leq |k| \leq \log R}(\tfrac{k}{r})\hat{\omega}_{x_r,r}(k)\big|^2 \gg \frac{\log R}{R}\sum_{\substack{R \leq r \leq 2R \\ r \equiv 1  [4]}}\sum_{\substack{\square \nmid s \leq \log R}}\bigg|\sum_{\substack{1 \leq k \leq \log R\\ \text{sf}(k)=s}}\frac{\sin(\pi c k)\sin(\pi \delta k)\cos(\pi (c+\delta)k)}{ k^2}\bigg|^2+o_R(1).
\end{equation*}Therefore, to show \eqref{second_moment_smoothed} it is enough to show that for any $r \equiv 1[4]$ there exists an $s$ which contributes $\gg 1$ to the sum over $s$, as the rest might be discarded by positivity. Rewriting $k$ in terms of its squarefree and square part, for any $r$ the above sum is the same as 
\begin{equation*}
    \sum_{\square \nmid s \leq \log R}\frac{1}{s^4}\bigg|\sum_{m \leq (\log R/s)^{1/2}}\frac{\sin(\pi cs m^2)\sin(\pi \delta sm^2)\cos(\pi (c+\delta)sm^2)}{m^4}\bigg|^2.
\end{equation*}Notice crucially that $m^{-4}$ in the inside sum decays rapidly, and especially $m\geq l$ contribute at most
    \begin{equation*}
        \bigg|\sum_{l \leq m \leq (\log R)^{1/2}}\frac{\sin(\pi c s m^2)\sin(\pi \delta s m^2)\cos(\pi (c+\delta)sm^2)}{m^4}\bigg|\leq \zeta(4)-\sum_{m=1}^{l-1}\frac{1}{m^4}.
    \end{equation*}Taking $l=2$, we see that it is enough to find a squarefree $s$ of size bounded only in terms of $c,\delta$ and not $r$ such that 
    \begin{equation}\label{small_squarefree_trig_ineq_1}
        \big|\sin(\pi c s )\sin(\pi \delta s)\cos(\pi (c+\delta ) s)\big|\geq 0.085.
    \end{equation}We can find such squarefree $s$ if we are able to show that for more than $2/5$ of integers $n \in \DD:=[\delta^{-1}/2 -\delta^{-0.99}, \delta^{-1}/2+\delta^{-0.99}]$ we have 
    \begin{equation*}
         | \sin(\pi c n)\sin(\pi \delta n)\cos(\pi(c+\delta)n)| \geq 0.091.
    \end{equation*}Then, since $\delta$ is small enough, more than $3/5$ of integers $n \in \DD$ are squarefree (see for example \cite{Moser_MacLeod}). Therefore, Dirichlet's pigeonhole principle guarantees the existence of a squarefree $s \ll_{\delta} 1$ satisfying \eqref{small_squarefree_trig_ineq_1}. However, note that by the Mean Value Theorem again, for any $n \in \DD$ we have 
    \begin{align}\label{small_squarefree_trig_ineq_3}  
 &\hspace{13pt} |\sin(\pi cn)\sin(\pi \delta n)\cos(\pi(c+\delta)n) + \sin^2(\pi c n)|\\
 &=    |\sin(\pi cn)\sin(\pi \delta n)\cos(\pi(c+\delta)n) - \sin(\pi c n)\sin(\pi /2)\cos(\pi/2+\pi cn)| \leq \delta^{0.001}\leq 0.001,
    \end{align}since $\delta$ is sufficiently small. For any $a,b \in \N, a< b$ we have
    \begin{align*}
        &\hspace{15pt}\sum_{a \leq n \leq b}\sin^2(\pi c n ) = \frac{1}{2}\sum_{a \leq n \leq b}(1-\cos(2 \pi cn)) = \frac{1}{2}\bigg((b-a+1)- \Re(\sum_{a \leq n \leq b}e(cn))\big)\\
        &=\frac{1}{2}\bigg((b-a+1)- \Re\big(e(ca)\frac{e(c(b-a+1))-1}{e(c)-1}\big)\bigg)\geq \frac{1}{2}\big((b-a+1)- \frac{1}{2|| c||}\big).
    \end{align*}Applying this to the sum over integers $n \in \DD$ we get 
    \begin{equation*}
        \sum_{n \in \DD}\sin^2(\pi cn ) \geq \delta^{-0.99}-1 - \frac{1}{4 ||c||}.
    \end{equation*}Since we have that $\delta \leq 10^{-7}||c||^{1.02}$ and $\sin ^2 (\alpha) \leq 1$ for any $\alpha \in \R$, this implies 
    \begin{equation*}
        \sum_{\substack{s \in \DD \\ \square \nmid s}}\sin^2(\pi c s) \geq \delta^{-0.99} - \frac{1}{4 ||c||}- \frac{4}{5}\delta^{-0.99}\geq \delta^{-0.99}/6
    \end{equation*}so that there exists at least one $s \in \DD$ such that 
    \begin{equation*}
        \sin^2(\pi c s) \geq 0.11.
    \end{equation*}This combined with \eqref{small_squarefree_trig_ineq_3} means that for any $r \in [R,2R], r \equiv 1[4]$ there is a squarefree $s \ll_{\delta,c} 1$ which satisfies \eqref{small_squarefree_trig_ineq_1}. Actually since we got rid of any mention of $r$ at this point, we showed that there exists one such $s$ which works for all $r$. Therefore, this $s$ contributes 
\begin{equation*}
    \gg \frac{1}{s^4} \gg_{\delta} 1
\end{equation*}to \eqref{preparing_for_siegel_walfisz}. This completes the proof of \eqref{second_moment_smoothed}. \par
The remainder of the argument is just a simple adaptation of the argument in \cite[Page~7]{harper2026lowerboundslowmoments}. Assume that $2/3\leq q<1.$ Then, we have 
\begin{align*}
     R&\ll \E^r \big|\sum_{n\leq r}(\tfrac{n}{r})\omega_{x_r,r}(n)\big|^2 \\
&\leq \bigg(\E^{r}\big|\sum_{n \leq r}(\tfrac{n}{r})\omega_{x_r,r}(n)\big|^{2q}\bigg)^{1/(2q)}\bigg(\E^r \big|\sum_{n \leq r}(\tfrac{n}{r})\omega_{x_r,r}(n)\big|^{(2q/(2q-1))}\bigg)^{(2q-1)/(2q)}\\
&\ll \bigg(\E^{r}\big|\sum_{n \leq r}(\tfrac{n}{r})\omega_{x_r,r}(n)\big|^{2q}\bigg)^{1/(2q)} \big(\E^r \big| \max_{N}|\sum_{n \leq N}(\tfrac{n}{r})\big|\big|^{2q/(2q-1)}\big)^{(2q-1)/(2q)}\\
&\ll \bigg(\E^{r}\big|\sum_{n \leq r}(\tfrac{n}{r})\omega_{x_r,r}(n)\big|^{2q}\bigg)^{1/(2q)} R^{1/2}
\end{align*}where the last two lines follow from \cite[Theorem~2]{Montgomery_Vaughan_1979} and Lemma \ref{partial_summation_bounded_on_smoothed_full_sum}. Theorem \ref{lower_bound} follows by raising both sides to the power $2q.$ For smaller $q$ the argument follows exactly the same as in \cite{harper2026lowerboundslowmoments}, again using Lemma \ref{partial_summation_bounded_on_smoothed_full_sum}. An identical application of Lemma \ref{partial_summation_bounded_on_smoothed_full_sum} together with Theorem \ref{lower_bound} implies Corollary \ref{magnitude_for_long_sums}.

\section{Sums of length $x\gg R^{1/2-o(1)}$ and the Fourier flip}
In this section we discuss the conjectural behaviour of character sums of longer size than the one covered by our results, which are essentially $R^{1/2-o(1)}$. We formulate the following hypothesis:
\begin{conjecture}\label{conjecture_1}
  Let $R$ be a large number. Then uniformly for any $x \leq R$ and any $0 \leq q \leq 1$, we have 
  \begin{equation*}
      \frac{\log R}{R}\sum_{\substack{R \leq r \leq 2R\\r \in \PP}}\bigg|\sum_{\substack{\square \nmid n \\ n \leq x}}(\tfrac{n}{r})\bigg|^{2q} \ll \bigg(\frac{x}{1+(1-q)\sqrt{\log \log x}}\bigg)^{q}.
  \end{equation*}
\end{conjecture}We see that for $x \gg R^{1/2}$, the above is better than the corresponding bound from \eqref{typical_size_harper}. This reflects our belief in the fact that \textit{there should not} be a Fourier flip for squarefree character sums. The reason for that is that the Fourier flip comes from the periodicity of characters, which seems to be destroyed for squarefree character sums. Without the obstruction of periodicity, we think that the Rademacher RMF model continues to be a good replica for a typical squarefree sum of Legendre symbols, which coupled with the results of \cite{HARPER_2020}, leads to the above conjecture. \par
On the other hand, as shown in the proof of Theorem \ref{lower_bound}, the Fourier flip can be utilised to give us non-trivial information about the behaviour of a typical ``long" full sum of Legendre symbols, given that we know something about the dual ``short" sum.  If we ignore the fractional part terms from  \eqref{connection}, the size of a typical full Legendre symbol sum should be the same as that of 
\begin{equation*}
    \sqrt{x}\sum_{\substack{\square \nmid n\\ n\leq x}}\frac{(\tfrac{n}{r})}{\sqrt{n}}.
\end{equation*}Then, assuming we know the average behaviour of the weighted squarefree sum for $x \ll r^{1/2}$, it could be possible to use the Fourier flip to recover the information about the average behaviour of the full sum of length $r/x \gg r^{1/2}$.  Hence, if one works out the average behaviour of the above weighted squarefree sum for $ r^{\epsilon} \ll x \ll r^{1/2}$, then coupled with the range we deal with in Theorem \ref{lower_bound} would give a reasonably complete understanding of the average behaviour of the full Legendre symbol sums. We end by noting that this average behaviour should be stranger than one might expect after seeing Corollary \ref{magnitude_for_long_sums}. Atherfold, Gerspach and Hamdan recently worked out the expected behaviour of the corresponding random model \cite{Atherfold_Gerspach_Hamdan}, where they showed that the behaviour of the $2q$th moment varies greatly depending on $0 \leq q \leq 1$. It seems likely that the same will be true for averages of characters.

\vspace{12pt}
\noindent {\em Acknowledgements.} The author would like to thank his supervisor, Adam Harper, for recommending this problem, guidance and comments on the previous versions of this paper. The author is supported by the Warwick Mathematics Institute Centre for Doctoral Training, and gratefully acknowledges funding from the Heilbronn Institute for Mathematical Research (HIMR) and the UK Engineering and Physical Sciences Research Council under the ``Additional Funding Programme for Mathematical Sciences" (Grant number: EP/V521917/1)

\vspace{12pt}
\noindent {\em AI disclosure.} In July 2026 the author used the free versions of ChatGPT and Gemini multiple times to look for language errors in an earlier version of this draft before checking them manually. No AI model has been used to provide other type of assistance while creating this paper. 

\vspace{12pt}
\noindent {\em Rights.} For the purpose of open access, the author has applied a Creative Commons Attribution (CC-BY) licence to any Author Accepted Manuscript version arising from this submission.

\bibliographystyle{amsplain}
\bibliography{refs}

\end{document}